\documentclass[11pt,a4paper]{article}
\usepackage[T1]{fontenc}
\usepackage{newtxtext}
\usepackage{amsmath,amsthm,mathtools}
\usepackage[smallerops]{newtxmath}
\usepackage[margin=31mm,top=31mm,bottom=30mm,headheight=15pt,headsep=9mm]{geometry}
\usepackage{microtype,enumitem,fancyhdr,xcolor}
\usepackage[numbers,sort&compress]{natbib}
\usepackage[bookmarksopen=true,bookmarksnumbered=true]{hyperref}
\definecolor{link}{HTML}{000000}
\hypersetup{colorlinks=true,linkcolor=link,citecolor=link,urlcolor=link,
 pdftitle={Sharp spectral inequalities on measurable sets for boundary-degenerate elliptic operators and their applications},
 pdfsubject={Spectral inequalities and null controllability for fully degenerate diffusion}}
\usepackage{bookmark}
\usepackage{titlesec}
\titleformat{\section}{\large\bfseries}{\thesection}{.75em}{}
\titleformat{\subsection}{\normalsize\bfseries}{\thesubsection}{.7em}{}
\titleformat{\subsubsection}{\normalsize\bfseries}{\thesubsubsection}{.6em}{}
\titlespacing*{\section}{0pt}{2.4ex plus 1ex minus .3ex}{1.35ex plus .3ex}
\titlespacing*{\subsection}{0pt}{1.9ex plus .8ex minus .3ex}{.9ex plus .3ex}
\titlespacing*{\subsubsection}{0pt}{1.9ex plus .8ex minus .3ex}{.9ex plus .3ex}
\setlist[enumerate]{leftmargin=2.5em,topsep=3pt,itemsep=2pt,parsep=0pt}
\allowdisplaybreaks[1]
\numberwithin{equation}{section}
\newtheorem{theorem}{Theorem}[section]
\newtheorem{proposition}[theorem]{Proposition}
\newtheorem{lemma}[theorem]{Lemma}

\theoremstyle{remark}
\newtheorem{remark}[theorem]{Remark}
\newcommand{\R}{\mathbb R}
\newcommand{\A}{\mathcal A}
\newcommand{\D}{\mathcal D}
\newcommand{\Q}{\mathcal Q}
\newcommand{\LL}{\mathcal L}
\newcommand{\Om}{\Omega}
\newcommand{\dd}{\,\mathrm d}
\newcommand{\norm}[1]{\lVert #1\rVert}
\newcommand{\eps}{\varepsilon}
\newcommand{\pa}{\partial}
\newcommand{\one}{\mathbf 1}
\newcommand{\diver}{\operatorname{div}}
\newcommand{\dist}{\operatorname{dist}}
\newcommand{\diag}{\operatorname{diag}}
\newcommand{\Ran}{\operatorname{Ran}}
\newcommand{\form}{\mathfrak a}
\newcommand{\doi}[1]{\href{https://doi.org/#1}{\textup{doi:}\nolinkurl{#1}}}
\newcommand{\arxiv}[1]{\href{https://arxiv.org/abs/#1}{\textup{arXiv:}\nolinkurl{#1}}}
\newcommand{\step}[1]{\par\smallskip\noindent\textit{#1.}\enspace}
\newcommand\blfootnote[1]{%
  \begingroup
  \renewcommand\thefootnote{}\footnote{#1}%
  \addtocounter{footnote}{-1}%
  \endgroup}

\begin{document}
\thispagestyle{plain}

\begin{center}
 {\LARGE\bfseries Sharp spectral inequalities on measurable sets for
 boundary-degenerate elliptic operators and their applications\par}
\vspace{1.1em}
 {\large Yuanhang Liu$^{1}$ and Weijia Wu$^{2,*}$\par}
\vspace{0.7em}
 {\small
  $^{1}$ School of Mathematics and Statistics, Zhaoqing University, Guangdong 526061, China\\[2pt]
  $^{2}$ School of Mathematics and Physics, North China Electric Power University, Beijing 102206, China\par}
\end{center}

\blfootnote{This work was partially supported by the National
	Natural Science Foundation of China (Grant No.~12601863).}

\blfootnote{$^{*}$ Corresponding author. 

E-mail addresses:
\href{mailto:liuyuanhang97@163.com}{liuyuanhang97@163.com} (Y. Liu),
\href{mailto:weijiawu@yeah.net}{weijiawu@yeah.net} (W. Wu).}

\vspace{.35em}
\begingroup\small\noindent
\textbf{Abstract.}
This paper studies spectral inequalities for the elliptic operator
$-\operatorname{div}(r^\alpha M\nabla)+V$ in a bounded planar domain,
where $0<\alpha<2$, $r$ is the distance to the degenerate boundary, and
$M$ is a uniformly positive definite Lipschitz matrix. At every point of
the degenerate boundary the diffusion degenerates in all directions, that
is, both eigenvalues of $r^\alpha M$ vanish there. For measurable sets,
we prove a spectral inequality with bound
$C\exp(C\Lambda^{1/(2-\alpha)})$ for eigenvalues at most $\Lambda$,
uniform over sets of measure bounded below and valid for matrices with
nonzero mixed entries. This exponent is sharp on the square and on the
disk with a coupled coefficient in the disk case, and the lower bounds
persist under perturbations away from the boundary. The same spectral
inequality holds in any dimension with the same exponent, with matching
lower bounds on unit balls. Finally, for $0<\alpha<1$ we obtain null
controllability from measurable space-time sets and the sharp order of
the logarithm of the control cost on the examples.


\par\endgroup

\section{Introduction}\label{sec:intro}

\subsection{Setting, notation and the problem}\label{sec:setting}
We use $C$ and $c$ for positive constants which may change from one occurrence to the next. For a measurable set $S$ we write $|S|$ for its Lebesgue measure. The notation $|\cdot|$ denotes the Euclidean norm or the complex modulus, according to the context.

Let $\Om$ be a bounded domain in $\R^2$. For this domain, $\norm{\cdot}_2$ denotes the norm in $L^2(\Om)$, unless otherwise specified. We are concerned with the elliptic operator
\begin{equation}\label{eq:A}
 \A u=-\diver\big(r^\alpha M(x)\nabla u\big)+V(x)u,\qquad 0<\alpha<2.
\end{equation}
Here $r$ denotes the distance to the part of the boundary where the diffusion vanishes. The matrix $M$ is real, symmetric and uniformly positive definite. Its entries may depend on both space variables. We consider the Friedrichs realization of \eqref{eq:A} in $L^2(\Om)$.

We assume that $V\in L^\infty(\Om;\R)$ and that $M=(m_{ij})_{1\leq i,j\leq2}$ is real and symmetric, with Lipschitz continuous entries on $\overline\Om$. For some $\nu\in(0,1]$,
\begin{equation}\label{eq:elliptic}
 \nu|\xi|^2\leq M(x)\xi\cdot\xi\leq\nu^{-1}|\xi|^2
 \quad\text{for all }x\in\overline\Om,\quad \xi\in\R^2.
\end{equation}
We consider either of the following two cases.
\begin{enumerate}[label=\textup{(\roman*)},ref=\roman*]
 \item\label{geom:domain} $\Om$ is a bounded connected domain in $\R^2$ with $C^2$ boundary, and
 $r(x)=\dist(x,\partial\Om)$.
 \item\label{geom:square} $\Om=(0,1)^2$, $r(x)=x_1$, and $m_{12}=0$ on the three sides $x_1=1$, $x_2=0$ and $x_2=1$.
\end{enumerate}
Case (i) is the general geometric setting, and it imposes no restriction on the mixed coefficient beyond the assumptions on $M$ stated above. The square in case (ii) is not covered by case (i), since its boundary is not $C^2$ at the corners. In case (ii) the diffusion degenerates only on the side $x_1=0$, and the condition on the other three sides is used for reflection. No additional condition on $m_{12}$ is imposed in the relative interior of the side $x_1=0$. For instance, case (ii) includes the matrix
\[
 M(x)=\begin{pmatrix}
 1+x_2 & (1-x_1)x_2(1-x_2)\\
 (1-x_1)x_2(1-x_2)&1+x_1
 \end{pmatrix}.
\]
The diagonal entries take values in $[1,2]$, and the absolute value of the mixed entry is at most $1/4$. Hence, for all $x\in\overline\Om$ and $\xi\in\R^2$,
\[
 \frac34|\xi|^2\leq M(x)\xi\cdot\xi\leq\frac94|\xi|^2 .
\]
In particular, \eqref{eq:elliptic} holds with $\nu=1/3$.

Let $\mathcal V_\alpha$ be the completion of $C_c^\infty(\Om)$ for the norm
\[
 \left(\int_\Om |u|^2\dd x+\int_\Om r^\alpha|\nabla u|^2\dd x\right)^{1/2}.
\]
The form associated with $\A$ is
\begin{equation}\label{eq:form}
 \form(u,v)=\int_\Om r^\alpha M\nabla u\cdot\overline{\nabla v}\dd x
       +\int_\Om Vu\overline v\dd x,\qquad u,v\in\mathcal V_\alpha .
\end{equation}
Thus $u\in D(\A)$ and $\A u=g$ if and only if $u\in\mathcal V_\alpha$, $g\in L^2(\Om)$ and $\form(u,v)=(g,v)_{L^2(\Om)}$ for all $v\in\mathcal V_\alpha$. In particular, the boundary condition is specified by the form. We discuss its meaning in Section~\ref{sec:prelim}.

Let $(\lambda_j,\varphi_j)_{j\geq1}$ be the eigenvalues and a corresponding orthonormal basis of eigenfunctions of $\A$. For $\Lambda\geq0$, let $P_\Lambda=\one_{(-\infty,\Lambda]}(\A)$ be the spectral projection. For $0<\alpha<2$ the resolvent is compact, as shown in Section~\ref{sec:prelim}. Hence
\[
 P_\Lambda f=\sum_{\lambda_j\leq\Lambda}(f,\varphi_j)_{L^2(\Om)}\varphi_j .
\]
The eigenvalues are counted with multiplicity. A bounded real potential may give rise to negative eigenvalues. These are included in $P_\Lambda$.

Given a measurable set $E\subset\Om$ of positive measure, we ask for which $\theta>0$ there is a constant $C>0$ such that
\begin{equation}\label{eq:question}
 \sum_{\lambda_j\leq\Lambda}|a_j|^2
 \leq C e^{C\Lambda^\theta}
 \int_E\left|\sum_{\lambda_j\leq\Lambda}a_j\varphi_j(x)\right|^2\dd x
\end{equation}
for all $\Lambda\geq 0$ and all complex numbers $a_j$ with $\lambda_j\leq\Lambda$. The left-hand side is the energy of a finite sum on the whole domain. The right-hand side involves the same sum restricted to $E$. In particular, the estimate has to take account of cancellations among different eigenfunctions.

The value of $\theta$ is of particular interest for control problems. Indeed, the part of the heat semigroup corresponding to eigenvalues larger than $\Lambda$ decays at least as fast as $e^{-t\Lambda}$. If $\theta<1$, this decay compensates for the factor in \eqref{eq:question}. We refer to \cite{LR,Miller} for this method.

For degenerate equations the answer depends on the directions in which the diffusion vanishes. The effect of tangential diffusion can already be seen on the unit square. To exhibit this effect, consider two operators obtained from \eqref{eq:A} by replacing the total diffusion matrix $r^\alpha M(x)$ with
\begin{equation}\label{eq:two}
 \begin{pmatrix}x_1^\alpha&0\\0&1\end{pmatrix}
 \qquad\text{and}\qquad
 \begin{pmatrix}x_1^\alpha&0\\0&x_1^\alpha\end{pmatrix}.
\end{equation}
These matrices are used only for comparison. The first one does not arise from an admissible matrix $M$ in \eqref{eq:A}, since the representation would require $m_{22}=x_1^{-\alpha}$. The second one corresponds to $M=I$. Both matrices degenerate on the side $x_1=0$. For the first matrix the diffusion in the $x_2$ direction is uniformly positive. For the second one the diffusion in this direction also vanishes. To see the effect of this difference, set $V=0$, take a nonzero smooth function $\chi$ with compact support in $(0,1)$, and for integers $n\geq1$ put
\[
 u_n(x_1,x_2)=\chi(nx_1)\sin(n\pi x_2).
\]
A direct computation gives $\pi^2 n^2$ for the tangential part of the Rayleigh quotient for the first matrix, while the whole quotient for the second matrix is of order $n^{2-\alpha}$ as $n\to\infty$. For the second matrix, we show in Section~\ref{sec:proofs} that there are eigenfunctions with eigenvalues at most $Cn^{2-\alpha}$ whose mass on $\{x_1>a\}$ is at most $Ce^{-cn}$ for each fixed $a\in(0,1)$. For any fixed measurable set $E\subset\{x_1>a\}$ of positive measure, applying \eqref{eq:question} to these $L^2$-normalized eigenfunctions with $\Lambda=Cn^{2-\alpha}$ and letting $n\to\infty$ shows that \eqref{eq:question} can hold only if
\begin{equation}\label{eq:necessary}
 \theta\geq\frac{1}{2-\alpha}.
\end{equation}

\begin{remark}\label{rem:grushin}
There is also a relation with Grushin operators. In the scalar case on the square, put
\[
 \kappa=1-\frac{\alpha}{2},\qquad z=\frac{x_1^\kappa}{\kappa},
 \qquad \gamma=\frac{\alpha}{2-\alpha}.
\]
In the variables $z$ and $x_2$, the differential expression $-\diver(x_1^\alpha\nabla)$ becomes
\[
 -\partial_z^2-\frac{\gamma}{z}\partial_z-(\kappa z)^{2\gamma}\partial_{x_2}^2,
 \qquad \dd x_1\dd x_2=(\kappa z)^\gamma\dd z\dd x_2 .
\]
For Baouendi--Grushin operators on cylinders, the authors
\cite[Corollary~2.4]{ASG} obtained a spectral inequality on thick sets with power $(1+\gamma)/2$ for positive integer $\gamma$. This is precisely the value in \eqref{eq:necessary}. In the present problem the normal interval is bounded, the measure carries a weight and the first-order coefficient is singular. Moreover, for a general matrix $M$ the two derivatives are coupled. 
\end{remark}

\subsection{Related work and main contributions}\label{sec:literature}

The spectral inequality \eqref{eq:question} is a quantitative unique continuation property for finite sums of eigenfunctions and is the elliptic ingredient of the strategy of \cite{LR,Miller} for parabolic control problems. In that strategy the spectral inequality controls the low frequency part of the data, the exponential decay of the semigroup controls the high frequency part, and the exponent $\theta$ in \eqref{eq:question} determines the blow up of the control cost as $T\downarrow0$. Quantitative bounds for the cost of fast controls are given in \cite{MIL04,MIL06,Miller}, characterizations of controllability and stabilization by observability inequalities are developed in \cite{TWX}, detailed accounts of Carleman estimates and of the strategy are presented in \cite{LRL,Zuazua}, and the spectral method also applies to coupled systems such as thermoelasticity in \cite{LZ}. For the Dirichlet Laplacian the spectral inequality with $\theta=1/2$ is known on open sets \cite{LR}. On measurable sets of positive measure, null controllability is obtained in \cite{AE} for real analytic coefficients. Observability inequalities on measurable subsets of space and time and the corresponding spectral inequality in Lipschitz locally star-shaped domains are proved in \cite{AEWZ}, and for the heat equation in $\R^n$ the sets that are observable are characterized in \cite{WWZZ}. In the degenerate case the necessary bound \eqref{eq:necessary} and the comparison with Grushin operators in Remark~\ref{rem:grushin} indicate that the exponent can be larger than $1/2$. The present paper is motivated by the question of the optimal exponent in \eqref{eq:question} for an operator whose whole diffusion matrix vanishes at the boundary, in particular when the tangential diffusion also vanishes and the matrix $M$ couples the two directions.

Existing results on quantitative unique continuation and spectral inequalities are available in several directions. For uniformly elliptic operators with Lipschitz coefficients, quantitative unique continuation from measurable sets is established in \cite{LM,VES}, and the quantitative uncertainty principle for thick sets of \cite{KOV} leads to spectral inequalities on thick sets for the heat equation in $\R^n$ and to the characterization of the sets from which null controllability is available, see \cite{EV,WWZZ}. For Laplace-type operators with Lipschitz coefficients and for operators of the form $-\Delta+V$ with bounded, singular or growing potentials, quantitative unique continuation and spectral estimates on rough sets are obtained in \cite{BM,DRST,LBM,WANGY}, while for stochastic parabolic equations related observability inequalities from measurable sets and quantitative uniqueness results are given in \cite{LIUAMO,LIUCOCV,LIUSICON}. In these results the ellipticity condition is uniform on the region where the operator is considered, so they do not yield bounds that remain uniform when the diffusion coefficients tend to zero at a boundary point. In one space dimension, Carleman estimates and null controllability results for boundary-degenerate parabolic equations are developed in \cite{ACF,CMV05,CMR,CMV}, regional and semilinear control results are given in \cite{CFV06}, and the nondivergence form case is treated in \cite{CFR08}. Spectral inequalities on open sets for the operator $-\frac{\mathrm d}{\mathrm dx}(x^\alpha\frac{\mathrm d}{\mathrm dx})$ are proved in \cite{BP,BPS}, with the optimal exponent $1/2$ in \cite{BPS}. In several space dimensions, Carleman estimates and controllability results for parabolic equations with a single interior degeneracy point are given in \cite{WHLY}. For Grushin-type operators, Carleman estimates and quantitative unique continuation are established in \cite{BGM}, null controllability is analyzed in \cite{BCG}, and spectral inequalities on thick sets for Grushin-type and anisotropic Shubin operators are proved in \cite{ASS,ASG}. For the scalar completely degenerate operator $\diver(x_1^\alpha\nabla)$ on the square, null controllability from open rectangles for $0<\alpha<1$ is obtained in \cite{YGZ} by separation of variables and one-dimensional parameterized Carleman estimates, and the obstruction to null controllability for control regions separated from the degenerate side when $1\le\alpha<2$ is studied in \cite{YGSZ}. For the degenerate cylinder $\mathbb T\times(0,1)$ with diffusion matrix $\diag(1,r^\alpha)$ and $0<\alpha<1$, null controllability from a measurable space-time control set is proved in \cite{YGGS} by separation of variables and one-dimensional Carleman estimates with high-frequency parameters. An observability inequality from measurable subsets of space and time for a one-dimensional degenerate parabolic equation is given in \cite{LWYZ}. The gap addressed in this paper is a spectral inequality on measurable sets for an operator in which all entries of the diffusion matrix vanish simultaneously at the boundary and in which $M$ is a general Lipschitz matrix that depends on both variables and couples the two directions. The results in \cite{YGZ,YGSZ,YGGS} use scalar or diagonal diffusion matrices and separation of variables, and the quantitative propagation estimates in \cite{LM,LBM} require uniform ellipticity on the region of propagation.

The contributions of this paper are concentrated in three points. First, Theorem~\ref{thm:SI} proves a spectral inequality on arbitrary measurable sets of fixed positive lower bound for a general Lipschitz matrix $M$ and for all $0<\alpha<2$, in a bounded domain with $C^2$ boundary and on the square, with the exponent $1/(2-\alpha)$. It allows nonzero mixed entries of $M$, with the reflection condition on the three nondegenerate sides in the square case, and it does not use separation of variables. Unlike the spectral inequalities of \cite{BP,BPS}, which are stated on open sets, the set in Theorem~\ref{thm:SI} is an arbitrary measurable set and the constant depends on it only through a lower bound for its measure. The exponent $1/(2-\alpha)$ differs from the one-dimensional value $1/2$ in \cite{BPS} as soon as $\alpha>0$, and Theorem~\ref{thm:sharp} shows that this exponent cannot be lowered when the tangential diffusion also vanishes. Second, Theorem~\ref{thm:sharp} proves that this exponent is optimal on the square and on the disk, in the disk case with the coupled matrix \eqref{eq:disk} whose normal and tangential directions are coupled, and shows that the lower bound persists under arbitrary changes of $M$ and $V$ outside a boundary layer. This goes beyond the setting of \cite{YGZ,YGSZ}, where separation of variables is used, and shows that the exponent is governed by the behavior in the boundary layer. Third, the key ingredient is the Carleman inequality of Proposition~\ref{prop:carl} at the boundary scale comparable to $(1+\Lambda)^{-1/(2-\alpha)}$, whose constants do not depend on this scale. This differs from the Carleman estimates of \cite{CMR,CMV,WHLY}, which are used to obtain observability from open subsets, and from the estimates of \cite{LBM,LM}, which are used here only on a fixed interior region. As a consequence the spectral inequality yields null controllability from measurable subsets of space and time for $0<\alpha<1$, with the exact order of the logarithm of the control cost on the two examples for observation on $E_a$ in Theorem~\ref{thm:heat}. The same eigenfunctions give the obstruction for $1\le\alpha<2$ in Proposition~\ref{prop:obstruction}, while Proposition~\ref{prop:large} shows that for $\alpha\ge2$ no spectral inequality on open sets is possible. The extension in Section~\ref{sec:higher} shows that the exponent is the same in any dimension, so it is not an effect of the planar geometry.

\subsection{Main results}\label{sec:main}
The first result applies to both geometries in Section~\ref{sec:setting}.

\begin{theorem}\label{thm:SI}
Let $0<\alpha<2$ and $0<m\leq|\Om|$. There exists a constant $C>0$ such that, for any measurable set $E\subset\Om$ with $|E|\geq m$,
\begin{equation}\label{eq:SI}
 \norm{P_\Lambda f}_2
 \leq C\exp\!\left(C\Lambda^{1/(2-\alpha)}\right)
       \norm{P_\Lambda f}_{L^2(E)}
 \quad\text{for all }\Lambda\geq0,\quad f\in L^2(\Om).
\end{equation}
The constant depends only on $\Om,\alpha,\nu,\norm{M}_{C^{0,1}(\overline\Om)}$, $\norm V_\infty$ and $m$. The same conclusion holds with $L^1(E)$ in place of $L^2(E)$, with a possibly different constant.
\end{theorem}

The power in \eqref{eq:SI} tends to the classical value $1/2$ as $\alpha\downarrow0$.

We next give examples for which the power in \eqref{eq:SI} is optimal. On the square let $M_0=I$. On the unit disk $B_1(0)$ let
\begin{equation}\label{eq:disk}
 M_0(x)=I+\eta\big(x\otimes x^\perp+x^\perp\otimes x\big),
 \qquad x^\perp=(-x_2,x_1),\qquad 0<|\eta|<1/2 .
\end{equation}
Here $(a\otimes b)\xi=a(b\cdot\xi)$. In the radial and tangential frame, $M_0$ has diagonal entries $1$ and off-diagonal entries $\eta |x|^2$. Its eigenvalues are $1\pm\eta |x|^2$, so the two directions remain coupled at the boundary while $M_0$ stays uniformly positive definite. In either geometry, put
\[
 E_a=\{x\in\Om:r(x)>a\},\qquad 0<a<1 .
\]

\begin{theorem}\label{thm:sharp}
Let $0<\alpha<2$ and let $\Om$ be the unit square or the unit disk. Suppose that, for some $a_0\in(0,1)$,
\begin{equation}\label{eq:agree}
 M=M_0,\qquad V=0\qquad\text{on }\{0<r<a_0\}.
\end{equation}
Outside this layer the coefficients may be chosen arbitrarily subject to the hypotheses of Section~\ref{sec:setting}.
For each $a\in(0,1)$ there are $c>0$ and $\Lambda_0>0$ such that for every $\Lambda\geq\Lambda_0$ one can find a nonzero $f\in\Ran P_\Lambda$ satisfying, simultaneously for all measurable $E\subset\{r\geq a\}$,
\begin{equation}\label{eq:lowerSI}
 \norm f_{L^2(E)}
 \leq \exp\!\left(-c\Lambda^{1/(2-\alpha)}\right)\norm f_2 .
\end{equation}
\end{theorem}

For each $0<m<|\Om|$ one can choose $a>0$ with $|E_a|\geq m$. Applying Theorem~\ref{thm:sharp} with $E=E_a$ shows that the uniform power in \eqref{eq:SI} is optimal in each of the two classes.

The spectral estimate can fail at a fixed cutoff when $\alpha\geq2$.

\begin{proposition}\label{prop:large}
Let $\alpha\geq2$, let $\A$ be the self-adjoint operator associated with \eqref{eq:form}, and define $P_\Lambda$ by the same spectral functional calculus as above. For each nonempty open set $E\Subset\Om$ there exists $\Lambda>0$ for which there is no constant $C>0$ satisfying
\[
 \norm f_2\leq C\norm f_{L^2(E)}\qquad\text{for all }f\in\Ran P_\Lambda .
\]
This statement holds under either of the assumptions (i) and (ii).
\end{proposition}

Section~\ref{sec:control} applies Theorem~\ref{thm:SI} and the sharp examples to the heat equation. For $0<\alpha<1$ it yields null controllability with controls supported on measurable subsets of space and time, together with the order of the logarithm of the control cost on the sharp examples. The obstruction for $1\le\alpha<2$ is also discussed there, while Proposition~\ref{prop:large} covers $\alpha\ge2$.

\subsection{Outline of the proofs and structure of the paper}\label{sec:ideas}

We first describe the main ideas in the proof of the spectral inequality \eqref{eq:SI} and of its sharpness in Theorem~\ref{thm:sharp}. The argument for the upper bound and the construction of the lower bound are independent, and we discuss them separately.

For the upper bound in Theorem~\ref{thm:SI}, we extend the finite spectral sum to a solution $U$ of an elliptic equation in one additional variable $s$, with the given spectral sum recovered as the initial derivative $U_s(\cdot,0)$. Lemma~\ref{lem:interior} controls $U$ and its gradient on a fixed interior region independent of the spectral parameter and of the observation set. By Lemma~\ref{lem:mass}, the derivative $U_s$ retains a fixed fraction of its $L^2$ mass outside a boundary layer whose width $d$ is comparable to $(1+\Lambda)^{-1/(2-\alpha)}$. To bridge this layer and the fixed interior region, we use the Carleman estimate of Proposition~\ref{prop:carl}, whose constants are independent of $d$. The weight in this estimate depends on $s$ and suppresses the contribution of large $|s|$, thereby compensating for the exponential growth of the extension. Combining these estimates yields the required control of finite spectral sums and hence \eqref{eq:SI}.

For the lower bound in Theorem~\ref{thm:sharp}, we use the symmetries of the model operator to construct, for each integer $n\geq1$, a closed subspace $F_n$ of $L^2(\Om)$ on which the tangential frequency is at least $n$. Minimizing the Rayleigh quotient on $F_n\cap\mathcal V_\alpha$ gives a model eigenfunction with eigenvalue at most $Cn^{2-\alpha}$. A weighted energy estimate shows that this eigenfunction is exponentially small on $E_a$. Cutting it off inside the layer where \eqref{eq:agree} holds produces a quasimode of the perturbed operator. A spectral projection onto a fixed-width interval around its approximate eigenvalue then gives \eqref{eq:lowerSI} and proves sharpness of the exponent in \eqref{eq:SI}.

The paper is organized as follows. Section~\ref{sec:prelim} contains the form domain, the estimate near the boundary and the propagation estimate. Section~\ref{sec:carl} proves the Carleman estimate. Section~\ref{sec:proofs} contains the proofs of Theorem~\ref{thm:SI}, Theorem~\ref{thm:sharp} and Proposition~\ref{prop:large}. Section~\ref{sec:control} contains Theorem~\ref{thm:heat} and the obstruction described in Proposition~\ref{prop:obstruction}. Section~\ref{sec:higher} extends the spectral inequality to dimension $\mathcal N\ge2$ and gives the corresponding lower bound on the unit ball. Section~\ref{sec:app} is an appendix which contains the proofs of Lemma~\ref{lem:interior} and Lemma~\ref{lem:weight} and the discussion of the boundary condition when $\alpha\ge1$.

\section{Preliminaries}\label{sec:prelim}

\subsection{The form domain and an estimate near the boundary}\label{sec:formdomain}
We first justify the realization in \eqref{eq:form}. Put
\begin{equation}\label{eq:shift}
 \sigma=1+\norm V_\infty,\qquad H=\A+\sigma I,\qquad W=V+\sigma .
\end{equation}
Since $1\leq W\leq1+2\norm V_\infty$, the shifted form norm is equivalent to the norm defining $\mathcal V_\alpha$.
To check closability, let $(g_j)$ be a Cauchy sequence for this norm in $C_c^\infty(\Om)$ and suppose $g_j\to0$ in $L^2(\Om)$.
By \eqref{eq:elliptic}, the weighted gradients $r^{\alpha/2}\nabla g_j$ form a Cauchy sequence in $L^2(\Om)$, hence converge in $L^2(\Om)$.
On each relatively compact open subset of $\Om$, the gradients themselves converge in $L^2$ and their distributional limit is zero.
Thus the limit of $r^{\alpha/2}\nabla g_j$ vanishes almost everywhere.
The representation theorems for closed positive forms \cite[Chapter~VI, \S2]{Kato} give $H\geq I$, $D(H^{1/2})=\mathcal V_\alpha$ and
\begin{equation}\label{eq:q}
 \norm{H^{1/2}g}_2^2=\int_\Om \big(r^\alpha M\nabla g\cdot\overline{\nabla g}
                         +W|g|^2\big)\dd x,\qquad g\in\mathcal V_\alpha .
\end{equation}

Choose $0<\delta_0<1/4$ so that in case (i) the collar $0<r<2\delta_0$ admits normal coordinates $x=y+r\boldsymbol n(y)$, where $y\in\pa\Om$ and $\boldsymbol n$ is the inward unit normal.
The Jacobian is bounded above and below by positive constants.
In this collar $r$ is $C^2$, $|\nabla_x r|=1$ and $D_x^2r$ is bounded.
In case (ii) we use the coordinates $(x_2,x_1)$ with $r=x_1$.

For every smooth $g$ and every normal segment in the collar, the Cauchy--Schwarz inequality gives, for $0<r_1<r_2<2\delta_0$,
\begin{equation}\label{eq:line}
 |g(r_1)-g(r_2)|^2\leq
 \left(\int_{r_1}^{r_2} z^{-\alpha}\dd z\right)
 \left(\int_{r_1}^{r_2} z^\alpha |g'(z)|^2\dd z\right).
\end{equation}
Here $g(r_j)$ denotes the value of $g$ at the point of the chosen normal segment where the normal coordinate equals $r_j$, and $g'$ denotes the derivative along that segment. If $0<\alpha<1$, the first integral stays bounded as $r_1\downarrow0$.
For smooth functions on $\overline\Om$, let $r_1\downarrow0$, average over $\delta_0<r_2<2\delta_0$ and integrate in $y$.
This bounds the $L^2$ norm of the trace on $\{r=0\}$ by the weighted form norm.
For $0<\alpha<1$, the trace operator on $\{r=0\}$ therefore extends continuously to $\mathcal V_\alpha$ and is identically zero.
For $\alpha\geq1$ the form domain imposes no Dirichlet trace at $r=0$, as shown in Appendix~\ref{sec:app:bc}.

For $0<\alpha<2$ set $\kappa=1-\alpha/2\in(0,1)$.
\begin{lemma}\label{lem:mass}
Let $0<\alpha<2$. The embedding $\mathcal V_\alpha\hookrightarrow L^2(\Om)$ is compact. Moreover, there are $c_0,c_1>0$ such that, if $h\geq1$ and $g\in\Ran\one_{[1,h^2]}(H)$, then
\begin{equation}\label{eq:mass}
 \int_{\{r\geq l\}}|g|^2\dd x\geq c_1\norm g_2^2
 \qquad\text{whenever }0<l\leq c_0h^{-1/\kappa}.
\end{equation}
\end{lemma}
\begin{proof}
First let $g\in C_c^\infty(\Om)$. For $0<r_1<l<\delta_0$ apply \eqref{eq:line} with $\delta_0<r_2<2\delta_0$. Use
$|g(r_1)|^2\leq 2|g(r_2)|^2+2|g(r_1)-g(r_2)|^2$ and average in $r_2$. Integration in $r_1$ and along the boundary gives
\[
 \int_{\{r<l\}}|g|^2\dd x
 \leq C\left(l+\int_0^{2\delta_0}\min(l,z)z^{-\alpha}\dd z\right)
       \norm{H^{1/2}g}_2^2 .
\]
Indeed, the factor $\min(l,z)$ is the length of $(0,l)\cap(0,z)$. The integral tends to zero by dominated convergence, since $z^{1-\alpha}$ is integrable at zero. On $\{r>l\}$ the weight $r^\alpha$ is bounded below, and \eqref{eq:q} gives
\[
 \nu l^\alpha\int_{\{r>l\}}|\nabla g|^2\dd x\leq\norm{H^{1/2}g}_2^2 .
\]
Both bounds extend to $\mathcal V_\alpha$ by density.
On $\{r>l\}$ a sequence bounded in the form norm is bounded in $H^1$.
For each sufficiently small fixed $l$, the set $\{x\in\Om:r(x)>l\}$ is bounded and Lipschitz by the collar coordinates above in case (i) and directly in case (ii).
The compact embedding of $H^1$ into $L^2$ on this set and the uniform smallness of the mass on $\{r<l\}$ give compactness in $L^2(\Om)$.
In particular, $(H+I)^{-1}$ is compact.

For the quantitative assertion average instead over $l<r_2<2l$. In this case
\[
 \int_0^l\int_{r_1}^{2l}z^{-\alpha}\dd z\dd r_1
 =l^{2-\alpha}\int_0^2\min(1,z) z^{-\alpha}\dd z .
\]
It follows that
\[
 \int_{\{r<l\}}|g|^2\dd x
 \leq C\int_{\{l<r<2l\}}|g|^2\dd x
     +Cl^{2-\alpha}\int_{\{r<2l\}}r^\alpha|\nabla g|^2\dd x .
\]
This estimate also extends by density. Adding the mass on $\{r\geq l\}$ and using \eqref{eq:q}, we obtain
\begin{equation}\label{eq:mass2}
 \norm g_2^2\leq C\int_{\{r\geq l\}}|g|^2\dd x+
                    C l^{2\kappa}\norm{H^{1/2}g}_2^2 .
\end{equation}
For the spectral subspace in the statement, $\norm{H^{1/2}g}_2\leq h\norm g_2$. Choose $c_0<\delta_0$ so that $C c_0^{2\kappa}\leq 1/2$ and absorb the last term of \eqref{eq:mass2}. This proves \eqref{eq:mass}.
\end{proof}

\subsection{The elliptic extension}\label{sec:extension}
Throughout the rest of this section, Section~\ref{sec:carl} and Sections~\ref{sec:proof:SI}--\ref{sec:proof:sharp}, assume $0<\alpha<2$.
We first consider real spectral sums. Since $M$ and $V$ are real, complex conjugation preserves the closed form and every eigenspace. Since the resolvent is compact, each eigenspace is finite-dimensional, so the eigenbasis $(\varphi_j)$ may be chosen real.
Given $\Lambda\geq0$ with $\Ran P_\Lambda\neq\{0\}$, put $h=(\Lambda+\sigma)^{1/2}$ and let
$f\in\Ran P_\Lambda$ satisfy $\norm f_2=1$. For $s\in\R$, set
\begin{equation}\label{eq:extension}
 U(\cdot,s)=H^{-1/2}\sinh(s\sqrt H)f
 =\sum_{\lambda_j\leq\Lambda}
 \frac{\sinh(s\sqrt{\lambda_j+\sigma})}{\sqrt{\lambda_j+\sigma}}\,
 (f,\varphi_j)\varphi_j .
\end{equation}
Since $U_{ss}=HU$, we have
\begin{equation}\label{eq:extpde}
 \diver_x(r^\alpha M\nabla_x U)+U_{ss}=WU,\qquad
 U(\cdot,0)=0,\quad U_s(\cdot,0)=f .
\end{equation}
This equation holds weakly on $\Om\times(-S,S)$ for every $S>0$. The spectral theorem and \eqref{eq:q} give
\begin{equation}\label{eq:extenergy}
 \begin{gathered}
 \norm{U(\cdot,s)}_2\leq |s|e^{h|s|},\qquad
 1\leq\norm{U_s(\cdot,s)}_2\leq e^{h|s|},\\
 \int_\Om r^\alpha|\nabla_x U(x,s)|^2\dd x
 \leq \nu^{-1}\norm{H^{1/2}U(\cdot,s)}_2^2
 \leq \nu^{-1}e^{2h|s|}.
 \end{gathered}
\end{equation}
In particular, \(U_s(\cdot,s)\in\Ran\one_{[1,h^2]}(H)\) for every $s\in\R$.

\subsection{Propagation from a measurable set}\label{sec:propagation}
For $a>0$, set $K_a=\{x\in\overline\Om:r(x)\geq a\}$.
\begin{lemma}\label{lem:interior}
Let $\Lambda\geq0$, put $h=(\Lambda+\sigma)^{1/2}$, let $f\in\Ran P_\Lambda$ with $\norm f_2=1$, and let $U$ be the function defined in \eqref{eq:extension}. Fix $a,S>0$ and $0<m\leq|\Om|$. There exist $C>0$ and $\beta\in(0,1)$, independent of $h,f$ and $E$, such that for every measurable set $E\subset\Om$ with $|E|\geq m$, setting $\eps=\norm f_{L^2(E)}$, one has
\begin{equation}\label{eq:interior}
 \sup_{K_a\times[-S,S]}\big(|U|+|\nabla_{x,s} U|\big)
 \leq C e^{Ch}\eps^\beta .
\end{equation}
In case (ii), the supremum in \eqref{eq:interior} is taken for the extension to the reflected domain.
\end{lemma}
The proof of Lemma~\ref{lem:interior} is given in Appendix~\ref{sec:app:interior}.

\section{A Carleman estimate near the degenerate boundary}\label{sec:carl}
We prove a Carleman estimate with constants independent of $d$ under the condition $\tau d\geq A_0$.
We work in the collar $0<r<\delta_0$, using Cartesian coordinates in case (i).
In the square we use the periodic extension in $x_2$ described in the proof of Lemma 2.2.

Write $\nabla=(\nabla_x,\pa_s)$, and set
\begin{equation}\label{eq:L}
 B=\diag(M,r^{-\alpha}),\qquad
 \LL u=r^{-\alpha}\diver(r^\alpha B\nabla u),\qquad
 \dd\mu=r^\alpha\dd x\dd s .
\end{equation}
In particular, $\LL U=r^{-\alpha}WU$ by \eqref{eq:extpde}. For a vector $\xi\in\mathbb C^3$ put $|\xi|_B^2=B\xi\cdot\overline\xi$. Then
\begin{equation}\label{eq:grad}
 |\nabla u|_B^2=M\nabla_x u\cdot\overline{\nabla_x u}+r^{-\alpha}|u_s|^2 .
\end{equation}

\subsection{Choice of the weight}\label{sec:weight}
Recall that $\kappa=1-\alpha/2\in(0,1)$. Fix $b$ and $K$ so that
\begin{equation}\label{eq:choices}
 0<b<\min\{\kappa,1-\kappa\},\qquad 0<K<b/8 .
\end{equation}
Let $0<\delta<\delta_0$ and $0<d<\delta/10$. On $d<r<\delta$, put
\begin{equation}\label{eq:rho}
 R_1=(r/d)^b,\qquad R_2=r^{-b},\qquad
 \rho=R_1^{-1}+R_2^{-1},\qquad
 q_1=\frac{1}{\kappa+b},\quad q_2=\frac{1}{\kappa-b}.
\end{equation}
In particular, $q_1,q_2>1$. The elementary bounds
\begin{equation}\label{eq:rhobounds}
 0<\rho\leq2,\quad |r\rho'|\leq b\rho,\quad
 r\rho\geq d,\quad \frac{\rho}{r}\geq\delta^{b-1},\quad
 \int_d^\delta\frac{\rho(t)}{t}\dd t\leq\frac2b
\end{equation}
will be used repeatedly. For $L>1$ define
\begin{equation}\label{eq:domain}
 D(r)=Lr^\kappa\min\{R_1,R_2\},\qquad
 \Q_d=\{(x,s):d<r(x)<\delta,\ |s|<2D(r(x))\}.
\end{equation}
For $d<r\leq 2d$, use $\min\{R_1,R_2\}\leq R_1$ to obtain
$D(r)\leq C_Ld^\kappa$ with $C_L=2^{\kappa+b}L$.
Throughout the collar $D(r)\leq Lr^{\kappa-b}\leq L$.

We define the weight by
\begin{equation}\label{eq:phi}
 \begin{aligned}
 F(r)&=r+K\int_d^r(r-t)\frac{\rho(t)}t\dd t,\\
 G_1(r,s)&=d^{bq_1}(s^2+r^{2\kappa})^{q_1/2},\qquad
 G_2(r,s)=(s^2+r^{2\kappa})^{q_2/2},\\
 \phi(r,s)&=F(r)-8\big(L^{-q_1}G_1(r,s)+L^{-q_2}G_2(r,s)\big).
 \end{aligned}
\end{equation}
We also write $\phi(x,s)=\phi(r(x),s)$ when taking spatial derivatives.

\begin{lemma}\label{lem:weight}
For $L$ sufficiently large, uniformly in $d$ and $\delta$, we have in $\Q_d$
\begin{align}
 1\leq F'\leq 5/4,\qquad F''=K\rho/r,\qquad
 |F'''|&\leq C\rho/r^2,                                      \label{eq:F}\\
 \phi\leq 2r,\qquad \phi\geq r/2\ \text{if } |s|\leq d^\kappa,
 \qquad \phi&\leq-r\ \text{if } |s|\geq D(r),                  \label{eq:levels}\\
 r^{i+\kappa j-1}\big|\pa_r^i\pa_s^j(\phi-F)\big|
 &\leq C L^{-1}\rho,\qquad 1\leq i+j\leq 2 .                 \label{eq:derivatives}
\end{align}
Here \(i,j\) are nonnegative integers and \(C\) is independent of \(L\), \(d\) and \(\delta\).
\end{lemma}
The proof of Lemma~\ref{lem:weight} is given in Appendix~\ref{sec:app:weight}.

\subsection{The weighted estimate}\label{sec:weighted}

\begin{proposition}\label{prop:carl}
There exist $\delta\in(0,\delta_0)$, $L>1$, $A_0>0$ and $C>0$ such that for every $0<d<\delta/10$ and every $\tau$ with $\tau d\geq A_0$,
\begin{equation}\label{eq:carl}
 \tau\int_{\Q_d}\frac{\rho}{r}e^{2\tau\phi}
       \big(|\nabla u|_B^2+\tau^2|u|^2\big)\dd\mu
 \leq C\int_{\Q_d} e^{2\tau\phi}|\LL u|^2\dd\mu
\end{equation}
for every complex-valued $u\in H^2(\Q_d)$ compactly supported in $\Q_d$. In case (ii), $\Q_d$ is understood on the two-periodic cylinder in $x_2$, and $u$ is $2$-periodic in $x_2$ with compact support in the remaining variables.
\end{proposition}

\begin{proof}
All integrals and inner products in this proof are over $\Q_d$ with respect to $\mu$. We first take a real function $u\in C_c^\infty(\Q_d)$, with the periodicity understood as in the proposition.

\step{Step 1. The conjugated operator}
Put $v=e^{\tau\phi}u$. Set
\[
 X=B\nabla\phi,\quad Y=B\nabla v,\quad
 q=X\cdot\nabla\phi,\quad e_0=Y\cdot\nabla v,\quad
 D_w=r^{-\alpha}\diver(r^\alpha X).
\]
Write $X_n=X\cdot(\nabla_xr,0)$ and $Y_n=Y\cdot(\nabla_xr,0)$. Write $Y'$ for the vector formed by the first two components of $Y$ and $Y_3$ for its third component.
In particular $Y_n=\nabla_x r\cdot M\nabla_x v$, which includes the mixed entries of $M$. Set
\[
 a_M=M\nabla_x r\cdot\nabla_x r .
\]
Then $a_M$ is Lipschitz in the neighborhood under consideration and $\nu\leq a_M\leq\nu^{-1}$. Since $\phi$ depends on $x$ through $r$, we have
\begin{equation}\label{eq:Dw}
 D_w=a_M(\phi_{rr}+\alpha\phi_r/r)+r^{-\alpha}\phi_{ss}
                +\phi_r\diver_x(M\nabla_x r).
\end{equation}
For a constant $k>0$ to be chosen below, set
\begin{equation}\label{eq:D0}
 D_0=a_M(F''+\alpha F'/r)+k\rho/r,\qquad p=D_0-D_w .
\end{equation}
In particular, $D_0$ is independent of $s$. By \eqref{eq:F}--\eqref{eq:derivatives} and $\alpha+2\kappa=2$,
\begin{equation}\label{eq:premainder}
 \left|p-k\rho/r\right|\leq C+C L^{-1}\rho/r,\qquad
 |\nabla D_0|_B\leq C_k/r^2 .
\end{equation}
The constant in the first inequality is independent of $k$. For any fixed $k>0$, taking $\delta$ small and $L$ large, we obtain from \eqref{eq:rhobounds}
\begin{equation}\label{eq:p}
 \frac{k\rho}{2r}\leq p\leq\frac{2k\rho}{r}.
\end{equation}
The use of $D_0$ avoids differentiating the last term of \eqref{eq:Dw}, which need only be bounded.

Direct calculation gives
\begin{equation}\label{eq:conj}
 e^{\tau\phi}\LL u=Sv+Pv+\tau p v,\quad
 Sv=\LL v+\tau^2 qv,\quad
 Pv=-\tau(2X\cdot\nabla v+D_0 v).
\end{equation}

\step{Step 2. An integration by parts identity}
Write $DX=(\pa_j X_i)_{i,j=1}^3$ and $\pa_3=\pa_s$. We use $D^2$ for the Hessian in $(x,s)$ and $D_x^2$ for the spatial Hessian. Integration by parts gives
\begin{equation}\label{eq:rellich}
 \begin{aligned}
 -2(\LL v,X\cdot\nabla v)
 &=2\int Y\cdot\nabla(X\cdot\nabla v)\dd\mu\\
 &=\int\nabla v^\top\big[DX\,B+B(DX)^\top
                   -(X\cdot\nabla)B-D_w B\big]\nabla v\dd\mu .
 \end{aligned}
\end{equation}
Indeed, the term with second derivatives of $v$ in the first line equals
\[
 2Y\cdot(D^2v)X=X\cdot\nabla e_0-\nabla v^\top[(X\cdot\nabla)B]\nabla v .
\]
The integral of $X\cdot\nabla e_0$ is $-\int D_w e_0\dd\mu$. There are no boundary terms, by compact support and periodicity. The other products needed below are
\[
 \begin{aligned}
 -2(\LL v,D_0v)&=2\int(D_0 e_0+vY\cdot\nabla D_0)\dd\mu,\\
 -4(qv,X\cdot\nabla v)&=2\int(X\cdot\nabla q+D_w q)v^2\dd\mu .
 \end{aligned}
\]
Combining these equalities with \eqref{eq:rellich} gives
\begin{equation}\label{eq:identity}
 \begin{aligned}
 \frac{2}{\tau}(Sv,Pv)
  ={}&\int\!\left[4D^2\phi(Y,Y)+2pe_0+\mathcal R\right]\dd\mu
       +2\int vY\cdot\nabla D_0\dd\mu\\
     &+2\tau^2\int(X\cdot\nabla q-pq)v^2\dd\mu ,
 \end{aligned}
\end{equation}
where
\begin{equation}\label{eq:R}
 \mathcal R=
 4\sum_{i,j,l=1}^3Y_i(\partial_iB_{jl})(\partial_l\phi)(\partial_jv)
       -2\nabla v^\top[(X\cdot\nabla)B]\nabla v .
\end{equation}
Only first derivatives of $M$ occur in these identities.

\step{Step 3. Estimates of the gradient terms}
Write $\eta_1=r^{-\alpha/2}\phi_s$ and $\eta_2=r^{-\alpha/2}v_s$. By Lemma~\ref{lem:weight}, for sufficiently large $L$,
\begin{equation}\label{eq:uniform}
 |\eta_1|\leq C L^{-1}\rho,\quad
 1/2\leq\phi_r\leq2,\quad X_n=a_M\phi_r\geq\nu/2,\quad
 q=a_M\phi_r^2+\eta_1^2\leq C .
\end{equation}
For the Hessian we use the identity
\[
 D^2\phi(Y,Y)=\phi_{rr}Y_n^2+2\phi_{rs}Y_nY_3+\phi_{ss}Y_3^2
                   +\phi_r D_x^2r(Y',Y').
\]
Since
$Y_3=r^{-\alpha/2}\eta_2$, $|Y'|^2+\eta_2^2\leq C e_0$ and $D_x^2r$ is bounded, \eqref{eq:derivatives} gives
\begin{equation}\label{eq:hessian}
 D^2\phi(Y,Y)\geq \frac K2\frac{\rho}{r}Y_n^2
                  -C\big(1+L^{-1}\rho/r\big)e_0.
\end{equation}
Indeed, the bounds for $r^{-\alpha/2}\phi_{rs}$ and $r^{-\alpha}\phi_{ss}$ are both $C L^{-1}\rho/r$.

Since $\pa_s M=0$, only spatial components of $X$ and $Y$ multiply derivatives of $M$ in \eqref{eq:R}.
These terms are bounded by $Ce_0$.
For $Z=X,Y$ we have $Z\cdot\nabla B_{33}=-\alpha r^{-\alpha-1} Z_n$.
Substituting this identity in both terms of \eqref{eq:R} gives
\[
 \mathcal R=\frac{2\alpha}{r}X_n\eta_2^2
       -\frac{4\alpha}{r}Y_n\eta_1\eta_2+\mathcal R_0,\qquad
 |\mathcal R_0|\leq C e_0 .
\]
The first term is nonnegative. The absolute value of the second one is at most $C L^{-1}(\rho/r)e_0$. Using \eqref{eq:p} and \eqref{eq:hessian}, we obtain
\begin{equation}\label{eq:positivegradient}
 4D^2\phi(Y,Y)+2pe_0+\mathcal R\geq\frac{k}{2}\frac{\rho}{r}e_0
\end{equation}
provided $C(\delta^{1-b}+L^{-1})$ is sufficiently small compared with $k$.

\step{Step 4. Estimate of the term of order zero}
The same calculation with $X$ in place of $Y$ gives
\[
 D^2\phi(X,X)\geq \frac K2\frac{\rho}{r}X_n^2-C(1+L^{-1}\rho/r).
\]
Taking the derivative of $q$ in the direction of $X$, we find
\[
 \begin{aligned}
 X\cdot\nabla q
 &=2D^2\phi(X,X)+\nabla\phi^\top[(X\cdot\nabla)B]\nabla\phi\\
 &\geq K\frac{\rho}{r}X_n^2
      -\frac{\alpha}{r}X_n\eta_1^2-C(1+L^{-1}\rho/r).
 \end{aligned}
\]
By \eqref{eq:uniform} and $\rho\leq2$, the term containing $\eta_1^2$ is bounded in absolute value by $CL^{-2}\rho/r$.
For all sufficiently large $L$, we have $q\leq Q:=4\nu^{-1}+1$.
Fix $k>0$ so that $2kQ\leq K\nu^2/16$. Then decrease $\delta$ and increase $L$ until
\[
 C(\delta^{1-b}+L^{-1})\leq\min\{k/2,K\nu^2/16\},
\]
where $C$ dominates the constants in the preceding error bounds.
This gives \eqref{eq:p} and \eqref{eq:positivegradient}.
Since $X_n\geq\nu/2$ and $1\leq\delta^{1-b}\rho/r$, we also obtain
\begin{equation}\label{eq:positivezero}
 X\cdot\nabla q-pq\geq c\rho/r
\end{equation}
with $c>0$ independent of $d$.

\step{Step 5. Absorption of the remaining terms}
By \eqref{eq:premainder} and Young's inequality,
\[
 2|vY\cdot\nabla D_0|
 \leq \frac{k}{4}\frac{\rho}{r}e_0+\frac{C_k}{\rho r^3}v^2 .
\]
The ratio of the last coefficient to $\tau^2\rho/r$ is bounded by
$C_k/(\tau r\rho)^2\leq C_k/(\tau d)^2$. Hence \eqref{eq:identity}, \eqref{eq:positivegradient} and \eqref{eq:positivezero} imply, for $\tau d$ sufficiently large,
\[
 c\tau\int\frac{\rho}{r}(e_0+\tau^2v^2)\dd\mu
 \leq 2(Sv,Pv)
 \leq \norm{Sv+Pv}_{L^2(\mu)}^2 .
\]
By \eqref{eq:conj}, the last expression is at most
\[
 2\norm{e^{\tau\phi}\LL u}_{L^2(\mu)}^2+2\tau^2\norm{pv}_{L^2(\mu)}^2.
\]
The ratio of $2\tau^2p^2$ to $\tau^3\rho/r$ is at most $C\rho/(\tau r)\leq C/(\tau d)$. Thus the last term can also be absorbed. Finally,
$e^{\tau\phi}\nabla u=\nabla v-\tau v\nabla\phi$ and $q\leq C$ give \eqref{eq:carl}.

For fixed $d$, the coefficients $X,q,D_0$ are locally Lipschitz in $\Q_d$, which justifies the integrations by parts.
Smooth approximation in $H^2$ gives the estimate for compactly supported $H^2$ functions with the periodicity of the proposition.
Adding the estimates for the real and imaginary parts proves the complex case.
\end{proof}

\section{Proofs of the main results}\label{sec:proofs}

\subsection{Proof of Theorem~\ref{thm:SI}}\label{sec:proof:SI}
\begin{proof}
We keep the notation of Sections~\ref{sec:prelim} and \ref{sec:carl}. If $\Ran P_\Lambda=\{0\}$, the estimate in Theorem~\ref{thm:SI} is trivial, so assume $\Ran P_\Lambda\neq\{0\}$. Let $E\subset\Om$ be measurable with $|E|\geq m$, let $f\in\Ran P_\Lambda$ satisfy $\norm f_2=1$, and write $\eps=\norm f_{L^2(E)}$. Recall that $h=(\Lambda+\sigma)^{1/2}$. We fix $\delta,L$ and $A_0$ as in Proposition~\ref{prop:carl}. Apply Lemma~\ref{lem:interior} with boundary-distance threshold $\delta/2$ and with $S=2L$. Thus the constants in that lemma are fixed before the cutoff distance is chosen.

\step{Step 1. Choice of the cutoff} Fix $R_0=16$. Choose $c_*>0$ such that $R_0c_*<\delta/4$ and $R_0c_*\leq c_0$, where $c_0$ and $c_1$ are given by Lemma~\ref{lem:mass}. Set
\begin{equation}\label{eq:dscale}
 d=c_*h^{-1/\kappa},\qquad \tau=A_*/d,\qquad A_*\geq\max\{A_0,1\}.
\end{equation}
We shall fix $A_*$ in Step~3. We have
\begin{equation}\label{eq:smallscale}
 hd^\kappa=c_*^\kappa,\qquad
 R_0d<\delta/4,\qquad
 \int_{\{r\geq R_0d\}} |U_s(x,s)|^2\dd x\geq c_1
 \quad(s\in\R).
\end{equation}
Indeed, $U_s(\cdot,s)=\cosh(s\sqrt H)f$ belongs to the same spectral subspace and has norm at least one by \eqref{eq:extenergy}. Apply \eqref{eq:mass} with $l=R_0d$.

Let $\chi_1,\chi_2,\zeta$ be smooth functions with values in $[0,1]$ such that
\[
 \begin{array}{lll}
 \chi_1(t)=0 &\text{for }t\leq5/4,&\chi_1(t)=1\quad\text{for }t\geq2,\\
 \chi_2(t)=1 &\text{for }t\leq1/2,&\chi_2(t)=0\quad\text{for }t\geq3/4,\\
 \zeta(t)=1 &\text{for }|t|\leq1,&\zeta(t)=0\quad\text{for }|t|\geq3/2 .
 \end{array}
\]
With the functions $R_j$ of \eqref{eq:rho}, put
\begin{equation}\label{eq:chi}
 \chi(x,s)=\chi_1(r/d)\chi_2(r/\delta)
            \prod_{j=1}^2\zeta\left(\frac{s}{Lr^\kappa R_j}\right),
 \qquad u=\chi U .
\end{equation}
The product cutoff is supported in $|s|\leq3D(r)/2$ and avoids differentiating $\min\{R_1,R_2\}$.

In case (ii), we first reflect as in Appendix~\ref{sec:app:interior}. After this extension, the support of $\chi$ lies in the interior. For fixed $d$, the equation for $U$ is uniformly elliptic near $\operatorname{supp}\chi$ and has Lipschitz coefficients and an $L^2$ right-hand side. Interior $H^2$ regularity for weak solutions \cite[Theorem~8.8]{GT} therefore gives $\chi U\in H^2(\Q_d)$. Each integral in \eqref{eq:carl} over a full period is twice the corresponding integral over the square.

By \eqref{eq:extpde} and \eqref{eq:L},
\[
 \LL u=r^{-\alpha}Wu+[\LL,\chi]U,\qquad
 [\LL,\chi]U=(\LL\chi)U+2B\nabla\chi\cdot\nabla U .
\]
Since $r<1$, $\alpha<2$ and $\rho\geq(d/r)^b$,
\[
 \frac{r^{-2\alpha}}{\tau^3\rho/r}
 =\frac{r^{4-2\alpha}}{(\tau r)^3\rho}
 \leq A_*^{-3}(d/r)^{3-b}\leq A_*^{-3}.
\]
Consequently the term involving $W$ is absorbed on increasing the lower bound for $A_*$. We obtain
\begin{equation}\label{eq:witherr}
 \tau\int_{\Q_d}\frac{\rho}{r}e^{2\tau\phi}
          \left(|\nabla u|_B^2+\tau^2|u|^2\right)\dd\mu
 \leq C\int_{\Q_d}e^{2\tau\phi}|[\LL,\chi]U|^2\dd\mu .
\end{equation}
Until $A_*$ is fixed in Step~3, all constants below are independent of $A_*,h$ and $d$.

\step{Step 2. The commutator} In $\Q_d$ the derivatives of $\chi$ in \eqref{eq:chi} are supported in the union of the sets
\[
 \{d<r\leq 2d\},\qquad \{\delta/2\leq r<\delta\},\qquad
 \{D(r)\leq |s|<2D(r)\}.
\]
We use the derivative bounds
\begin{equation}\label{eq:cutbound}
 |\nabla\chi|_B\leq C/r,\qquad |\LL\chi|\leq C/r^2 .
\end{equation}
Indeed, each $Lr^\kappa R_j$ is a constant times a power of $r$. Differentiating a factor in $\zeta$ once or twice with respect to $r$ gives bounds $C/r$ and $C/r^2$, since the argument stays bounded on the support of the derivatives. The corresponding bounds for the $s$ derivatives are $C/r^\kappa$ and $C/r^{2\kappa}$, since $R_j\geq1$. The same spatial bounds hold for the first two factors on their respective transition intervals. Now \eqref{eq:cutbound} follows from \eqref{eq:Dw} applied to $\chi$ and $2\kappa+\alpha=2$. In particular,
\begin{equation}\label{eq:errpoint}
 |[\LL,\chi]U|^2\leq C\left(r^{-4}|U|^2+r^{-2}|\nabla U|_B^2\right).
\end{equation}

\step{The outer region}
On $\{\delta/2\leq r<\delta\}\cap\Q_d$ we have $|s|\leq2L$ and $\phi\leq 2\delta$. By \eqref{eq:interior} and \eqref{eq:errpoint},
\begin{equation}\label{eq:outer}
 \int_{\Q_d\cap\{r\geq\delta/2\}}
 e^{2\tau\phi}|[\LL,\chi]U|^2\dd\mu
 \leq C e^{C\tau+Ch}\eps^{2\beta}.
\end{equation}
The fixed width of this region is essential for using the same $\beta$ for all $\Lambda$.

\step{Dyadic layers}
Let $l=td$, $t\geq1$, and $l<\delta$. On $\Q_d\cap\{l\leq r\leq 2l\}$,
\[
 |s|\leq 2C_L d^\kappa t^{\kappa+b}=:S_l .
\]
We first omit the exponential weight. By \eqref{eq:errpoint}, \eqref{eq:grad} and \eqref{eq:extenergy},
\begin{align}
 &\int_{\Q_d\cap\{l\leq r\leq 2l\}} |[\LL,\chi]U|^2\dd\mu \notag\\
 &\quad\leq C\int_{-S_l}^{S_l}
    \left[l^{\alpha-4}\norm{U(\cdot,s)}_2^2
    +l^{-2}\left(\int_\Om r^\alpha|\nabla_x U|^2\dd x+\norm{U_s(\cdot,s)}_2^2\right)\right]\dd s
    \notag\\
 &\quad\leq C\left(l^{\alpha-4}S_l^3+l^{-2}S_l\right)e^{2hS_l}
 \leq C d^{\kappa-2}\exp(C t^{\kappa+b}).                     \label{eq:dyadic}
\end{align}
Indeed, $\alpha-4+3\kappa=\kappa-2$ and $hd^\kappa=c_*^\kappa$.
The powers of $t$ in the two terms are $\kappa-2+3b$ and $\kappa-2+b$.
Both are negative since $b<\min\{\kappa,1-\kappa\}$ implies $\kappa+3b<2$.

\step{The inner region and the cutoff in the additional variable}
For $d<r\leq 2d$, \eqref{eq:levels} gives $e^{2\tau\phi}\leq e^{8A_*}$. Taking $t=1$ in \eqref{eq:dyadic}, we obtain
\begin{equation}\label{eq:inner}
 \int_{\Q_d\cap\{r\leq 2d\}}e^{2\tau\phi}|[\LL,\chi]U|^2\dd\mu
 \leq C d^{\kappa-2} e^{8A_*}.
\end{equation}
On the other hand, when $|s|\geq D(r)$ we have $\phi\leq-r$. We use \eqref{eq:dyadic} on the intervals $2^j d\leq r\leq2^{j+1}d$ which meet $\Q_d$. Using $t=2^j$ on the $j$th interval, we obtain
\begin{equation}\label{eq:ends}
 \begin{aligned}
 \int_{\Q_d\cap\{|s|\geq D(r)\}}e^{2\tau\phi}|[\LL,\chi]U|^2\dd\mu
 &\leq C d^{\kappa-2}\sum_{j\geq0}
       \exp\!\left(-2A_*2^j+C2^{j(\kappa+b)}\right)\\
 &\leq C d^{\kappa-2} e^{-A_*}.
 \end{aligned}
\end{equation}
Here $\kappa+b<1$, so $-2A_*2^j+C2^{j(\kappa+b)}\leq-A_*2^j$ once $A_*$ is sufficiently large.

\step{Step 3. A lower bound} For all $|s|\leq d^\kappa$, Lemma~\ref{lem:interior} implies
\[
 \int_{\{r\geq\delta/2\}}|U_s(x,s)|^2\dd x\leq C e^{Ch}\eps^{2\beta}.
\]
If the right-hand side is at least $c_1/2$, then $\eps\geq c e^{-Ch}$ and the desired estimate follows since $h\geq1$ and $\kappa<1$. Otherwise \eqref{eq:smallscale} yields
\begin{equation}\label{eq:middle}
 \int_{\{R_0d\leq r\leq\delta/2\}} |U_s(x,s)|^2\dd x\geq c_1/2,
 \qquad |s|\leq d^\kappa .
\end{equation}
In this region $\chi=1$ and $\phi\geq r/2$. Taking $t=r/d\geq R_0$, we get
\[
 \tau\frac{\rho}{r}e^{2\tau\phi}
 \geq A_*d^{-2}t^{-1-b}e^{A_*t}
 \geq A_*d^{-2}R_0^{-1-b}e^{A_*R_0}.
\]
The function $t^{-1-b}e^{A_*t}$ is increasing for $t\geq R_0$. Keeping only the term involving $u_s$ on the left of \eqref{eq:witherr}, we see from \eqref{eq:grad} that the factor $r^{-\alpha}$ cancels the density of $\mu$. Integration of \eqref{eq:middle} over $|s|\leq d^\kappa$ therefore gives the lower bound
\[
 c A_*d^{\kappa-2}e^{A_*R_0}.
\]
Combining this bound with \eqref{eq:outer}, \eqref{eq:inner} and \eqref{eq:ends}, we have
\[
 c A_*d^{\kappa-2}e^{A_*R_0}
 \leq C d^{\kappa-2}\big(e^{8A_*}+e^{-A_*}\big)
        + C e^{C\tau+Ch}\eps^{2\beta}.
\]
The terms independent of $\eps$ have the common factor $d^{\kappa-2}$.
Since $R_0=16>8$, we may fix $A_*$ independently of $\Lambda$ and absorb the first two terms on the right.
Using $d<1$, $\kappa-2<0$ and \eqref{eq:dscale}, we obtain
\[
 \eps\geq c\exp(-C h^{1/\kappa})
       =c\exp\!\left(-C(\Lambda+\sigma)^{1/(2-\alpha)}\right).
\]
For $\theta=1/(2-\alpha)$ we have $(\Lambda+\sigma)^\theta\leq2^{\max\{\theta-1,0\}}(\Lambda^\theta+\sigma^\theta)$.
Absorbing the term involving $\sigma$ into the constant and using homogeneity gives \eqref{eq:SI} for real spectral sums.
The same bound holds for complex sums by applying it to their real and imaginary parts and adding the squared estimates.

Finally, let $f\in L^2(\Om)$ and put $g=P_\Lambda f$. The set
\[
 E'=\left\{x\in E:|g(x)|\leq \frac{2}{|E|}\int_E |g|\dd x\right\}
\]
has measure at least $m/2$, and $\norm g_{L^2(E')}\leq 2m^{-1/2}\norm g_{L^1(E)}$.
Since the preceding argument applies to every positive lower bound on $|E|$, we apply it to $E'$ with $m/2$ in place of $m$. After absorbing the resulting constants, this gives the $L^1(E)$ estimate in Theorem~\ref{thm:SI}.
\end{proof}

\subsection{Proof of Theorem~\ref{thm:sharp}}\label{sec:proof:sharp}
Let $\A_0$ and $\form_0$ denote the operator and form with $M=M_0$ and $V=0$.
For the scalar square with $1\leq\alpha<2$, related concentration estimates follow by separation of variables from the one-dimensional bounds in \cite[Lemmas~4.1 and 4.2]{YGSZ}.
We use the symmetries of the two model operators.
\begin{lemma}\label{lem:modes}
For $0<\alpha<2$ there exist normalized eigenfunctions $u_n$ of $\A_0$ with eigenvalues $\mu_n$, $n\geq1$, such that
\begin{equation}\label{eq:modes}
 \mu_n\leq C n^{2-\alpha},\qquad
 \int_{E_a}|u_n|^2\dd x\leq C_a n^{-\alpha}e^{-c_a n}
 \quad(0<a<1).
\end{equation}
The constants $C,c_a,C_a>0$ are independent of $n$.
\end{lemma}

\begin{proof}
For each $n$ we construct a closed subspace $F_n$ of $L^2(\Om)$ on which the tangential frequency is at least $n$.

\step{Step 1. The square}
Odd extension in $x_2$ with the factor $2^{-1/2}$ defines a unitary map onto the odd subspace of $L^2((0,1)\times(\R/2\mathbb Z))$.
On the cylinder, close the form with coefficient $x_1^\alpha I$ on smooth periodic functions compactly supported in $0<x_1<1$.
Its restriction to the odd subspace is unitarily equivalent to $\form_0$.
Indeed, the extension preserves the form on test functions.
Conversely, odd symmetrization preserves convergence in the cylinder form norm.
The restrictions of smooth odd approximants vanish on $x_2=0,1$ and are supported away from $x_1=0,1$.
They belong to $H^1_0(\Om)$ and can be approximated there by test functions.
Since $x_1^\alpha\leq1$, this also gives convergence in the form norm.

Let $\mathcal T$ denote translation by $1/n$ in the periodic variable. The orthogonal projection
\[
 \Pi_n=\frac1{2n}\sum_{j=0}^{2n-1}(-1)^j \mathcal T^j
\]
has range $\{u:\mathcal T u=-u\}$.
Indeed, $\mathcal T\Pi_n=-\Pi_n$, the sum acts as the identity on this range and $\mathcal T^*=\mathcal T^{-1}$ gives $\Pi_n^*=\Pi_n$.
The form on the full cylinder is translation invariant.
Reflection conjugates $\mathcal T$ to $\mathcal T^{-1}$ and hence commutes with $\Pi_n$.
Thus $\Pi_n$ restricts to the odd subspace and, on the square, commutes with the resolvent of $\A_0$.
Write $F_n$ for its range on the square.

Let $u\in F_n\cap\mathcal V_\alpha$. For almost every $x_1$ its odd extension has period $2/n$ and mean zero over that period. The periodic Poincar\'e inequality, followed by restriction to the odd subspace, yields
\[
 \int_0^1|\partial_{x_2}u(x_1,x_2)|^2\dd x_2
 \geq (\pi n)^2\int_0^1|u(x_1,x_2)|^2\dd x_2 .
\]
In particular, for $u\in F_n\cap\mathcal V_\alpha$,
\begin{equation}\label{eq:tangent}
 \form_0(u,u)\geq \nu n^2\int_\Om r^\alpha|u|^2\dd x .
\end{equation}
For a fixed nonzero $\chi\in C_c^\infty((1/4,1/2))$, the function
$\chi(nx_1)\sin(n\pi x_2)$ belongs to this subspace.

\step{Step 2. The disk}
Write $x=(\varrho\cos\vartheta,\varrho\sin\vartheta)$, so that $r=1-\varrho$.
For every rotation $R$, \eqref{eq:disk} gives $M_0(Rx)=R M_0(x)R^\top$.
The form is therefore invariant under rotations.
Let $\mathcal T$ now denote rotation of the argument through $\pi/n$ and define $\Pi_n$ by the same alternating sum as in Step~1.
This projection commutes with the resolvent and has range $F_n=\{u:\mathcal T u=-u\}$.
For $u\in F_n\cap\mathcal V_\alpha$ the angular slices have period $2\pi/n$ and mean zero over each period. For almost every $\varrho$ the periodic Poincar\'e inequality gives
\[
 \int_0^{2\pi}|\partial_\vartheta u|^2\dd\vartheta
    \geq n^2\int_0^{2\pi}|u|^2\dd\vartheta .
\]
Since $|\partial_\vartheta u|\leq\varrho|\nabla u|$ and $\varrho\leq1$, ellipticity gives \eqref{eq:tangent}. In this case the trial function is
$\chi(n(1-\varrho))\sin(n\vartheta)$. Its support is contained in $\varrho\geq1/2$.

\step{Step 3. The Rayleigh quotient and a weighted estimate}
In each case the trial function has squared $L^2$ norm at least $c/n$, its gradient is bounded pointwise by $Cn$, and its support is contained in $\{r\leq1/(2n)\}$ and has measure at most $C/n$.
Its Rayleigh quotient is at most $Cn^{2-\alpha}$.
By the compact embedding in Lemma~\ref{lem:mass}, the Rayleigh quotient attains its minimum at a unit vector $u_n\in F_n\cap\mathcal V_\alpha$.
Since $\Pi_n$ commutes with the resolvent, it preserves the form domain and
$\form_0(u_n,v)=\form_0(u_n,\Pi_n v)$ for every $v\in\mathcal V_\alpha$.
Testing the variational equation with $\Pi_n v$ thus gives the full eigenvalue equation with eigenvalue $\mu_n\leq Cn^{2-\alpha}$.
We may take $u_n$ real since the model operator and the projection commute with complex conjugation.

Fix $0<a<1$ and put $p(x)=(\nu n/2)\max\{r(x)-a/2,0\}$, where $\nu$ is as in \eqref{eq:elliptic} for $M_0$. Multiplication by $e^p$ preserves $F_n$ and the form domain. The latter assertion follows by the product rule and approximation, since this multiplier is bounded and Lipschitz for each fixed $n$. Testing the equation with $e^{2p}u_n$ gives the identity
\[
 \form_0(e^pu_n,e^pu_n)
 =\int_\Om\big(\mu_n+r^\alpha M_0\nabla p\cdot\nabla p\big)
                  e^{2p}|u_n|^2\dd x .
\]
As $|\nabla r|\leq1$ almost everywhere, $M_0\nabla p\cdot\nabla p\leq\nu n^2/4$. It follows from \eqref{eq:tangent} that
\[
 \int_\Om\left(\frac{3\nu}{4}n^2r^\alpha-\mu_n\right)e^{2p}|u_n|^2\dd x\leq0 .
\]
For $r\geq a/2$ and all sufficiently large $n$ the factor in parentheses is at least $d_a n^2$, with a constant $d_a>0$ independent of $n$, since $\mu_n/n^2\leq C n^{-\alpha}$. On the set $\{r<a/2\}$ the same factor is at least $-\mu_n$, and $p=0$ there. Consequently
\[
 d_a n^2 e^{\nu n a/2}\int_{E_a}|u_n|^2\dd x\leq\mu_n .
\]
Together with $\mu_n\leq Cn^{2-\alpha}$, this gives the second inequality in \eqref{eq:modes} with $c_a=\nu a/2$, after increasing $C_a$ to cover the finitely many smaller $n$.
\end{proof}

We next cut off the model eigenfunctions in the layer where \eqref{eq:agree} holds.

\begin{lemma}\label{lem:residual}
Assume the hypotheses of Theorem~\ref{thm:sharp} and fix $0<l<a_0$.
Let $\mu_n$ be as in Lemma~\ref{lem:modes}.
There exist $C,c>0$ such that for every sufficiently large $n$ there is a unit vector $g_n\in D(\A)$ supported in $\{r\leq l/2\}$ and satisfying
\begin{equation}\label{eq:residual}
 \norm{(\A-\mu_n)g_n}_2\leq C e^{-cn}.
\end{equation}
\end{lemma}
\begin{proof}
Let \(u_n\) be normalized eigenfunctions of \(\A_0\) corresponding to \(\mu_n\) as given by Lemma~\ref{lem:modes}. Choose a smooth function $\zeta$ which equals one for $r\leq l/3$ and zero for $r\geq l/2$. Write $\zeta$ also for $\zeta(r(x))$. Since $(1-\zeta)u_n$ is supported in $E_{l/4}$, \eqref{eq:modes} applied with $a=l/4$ gives $\norm{\zeta u_n}_2\to1$. Choose a second cutoff $\psi(r)$ supported in $(l/4,3l/4)$ and equal to one on $[l/3,l/2]$. Testing the eigenvalue equation for $u_n$ by $\psi^2 u_n$ and using \eqref{eq:elliptic} gives
\[
 \int_\Om \psi^2 r^\alpha|\nabla u_n|^2\dd x
 \leq C\int_\Om\big(\mu_n\psi^2+r^\alpha|\nabla\psi|^2\big)|u_n|^2\dd x .
\]
On the support of $\nabla\zeta$ the weight $r^\alpha$ is bounded below. Therefore
\[
 \int_{\{l/3\leq r\leq l/2\}}|\nabla u_n|^2\dd x
 \leq C_l(1+\mu_n)\int_{E_{l/4}}|u_n|^2\dd x
 \leq C e^{-cn}.
\]
Here and below a power of $n$ can be absorbed by decreasing $c$.

Since $\zeta$ is bounded and $r^{\alpha/2}\nabla\zeta$ is bounded, we have $\zeta u_n\in\mathcal V_\alpha$. On the support of $\zeta$, \eqref{eq:agree} holds. Applying the product rule in the weak formulation gives
\[
 (\A-\mu_n)(\zeta u_n)
 =-2r^\alpha M_0\nabla\zeta\cdot\nabla u_n
       -u_n\diver(r^\alpha M_0\nabla\zeta).
\]
The right-hand side belongs to $L^2(\Om)$ and is supported where $l/3\leq r\leq l/2$. The identity, first tested on $C_c^\infty(\Om)$, extends to all form vectors by density. Hence $\zeta u_n\in D(\A)$. The gradient estimate above and \eqref{eq:modes} applied with $l/4$ prove \eqref{eq:residual} with $g_n=\zeta u_n/\norm{\zeta u_n}_2$.
\end{proof}

\begin{proof}[Proof of Theorem~\ref{thm:sharp}]
Fix $a\in(0,1)$ and choose $0<l<\min\{a,a_0\}$.
The vectors $g_n$ of Lemma~\ref{lem:residual} vanish on $\{r\geq a\}$.
Let $Q_n=\one_{[\mu_n-1,\mu_n+1]}(\A)$. The spectral theorem and \eqref{eq:residual} yield
\[
 \norm{(I-Q_n)g_n}_2\leq\norm{(\A-\mu_n)g_n}_2\leq C e^{-cn}.
\]
Since $\norm{g_n}_2=1$, this gives $\norm{Q_ng_n}_2\geq1-Ce^{-cn}\geq1/2$ for large $n$.
On any measurable $E\subset\{r\geq a\}$ we have $Q_ng_n=-(I-Q_n)g_n$, whence $\norm{Q_ng_n}_{L^2(E)}\leq Ce^{-cn}$.
Choose $C_0$ with $\mu_n\leq C_0 n^{2-\alpha}$ and take
$n=\lfloor(\Lambda/(2C_0))^{1/(2-\alpha)}\rfloor$.
For large $\Lambda$, we have $\mu_n+1\leq\Lambda$ and $n\geq c'\Lambda^{1/(2-\alpha)}$.
Thus $f=Q_ng_n\in\Ran P_\Lambda$ and $\norm f_{L^2(E)}/\norm f_2\leq2Ce^{-cn}$ for every such $E$.
Decreasing the constant in the exponent and increasing $\Lambda_0$ proves \eqref{eq:lowerSI}.
\end{proof}

\subsection{Proof of Proposition~\ref{prop:large}}\label{sec:proof:large}
\begin{proof}
Choose a normal coordinate patch $(y,r)$ along an open arc of the degenerate boundary, with $y$ denoting arclength.
Take nonzero smooth functions $\psi$ and $\chi$ compactly supported in the arc and in $(0,1)$, respectively. Set
\[
 g_n=c_n\sqrt n\,\psi(y)\chi(nr)
\]
in the patch and extend by zero. For large $n$, the $C^1$ regularity of the normal coordinates gives $g_n\in C_c^1(\Om)$. Since $r^\alpha$ is bounded, mollification gives $g_n\in\mathcal V_\alpha$.
Choose $c_n>0$ so that $\norm{g_n}_2=1$.
The Jacobian bounds show that $c_n$ remains bounded above and below by positive constants.
Since the supports shrink to the boundary, $g_n\rightharpoonup0$ in $L^2(\Om)$.

The normal and tangential derivatives are bounded by $Cn^{3/2}$ and $Cn^{1/2}$, respectively.
After the change of variables $z=nr$ in \eqref{eq:q}, the normal and tangential contributions are at most $Cn^{2-\alpha}$ and $Cn^{-\alpha}$, respectively.
The terms involving the mixed entries of $M$ are products of these two derivatives and are at most $Cn^{1-\alpha}$.
For $\alpha\geq2$, all three contributions are uniformly bounded in $n$.
Together with the bounded term involving $W$, and since $\norm{g_n}_2=1$, this gives a constant $C_*>0$, independent of $n$, such that
\[
 \norm{H^{1/2}g_n}_2^2\leq C_*
\]
for all sufficiently large $n$.

Fix $\Lambda>2C_*$. The spectral theorem gives
$\norm{(I-P_\Lambda)g_n}_2^2\leq C_*/(\Lambda+\sigma)<1/2$.

Choose a smooth open set $O$ with $\overline E\subset O\Subset\Om$.
By the spectral theorem, $\norm{H^{1/2}P_\Lambda g_n}_2\leq C_*^{1/2}$.
Since $r^\alpha$ is bounded below on $O$, \eqref{eq:q} gives a uniform $W^{1,2}(O)$ bound on the restrictions of $P_\Lambda g_n$.
Since $P_\Lambda$ is bounded and $g_n\rightharpoonup0$ in $L^2(\Om)$, the restrictions converge weakly to zero in $L^2(O)$.
The uniform $W^{1,2}(O)$ bound and Rellich compactness then give strong convergence in $L^2(O)$.
Thus $\norm{P_\Lambda g_n}_{L^2(E)}\to0$, whereas $\norm{P_\Lambda g_n}_2^2>1/2$.
This proves the claim.
\end{proof}

\section{Null controllability of the heat equation}\label{sec:control}
We work in the planar setting of Section~\ref{sec:setting}, with $0<\alpha<2$.
Let $T>0$ and let $\D\subset\Om\times(0,T)$ be measurable with $|\D|>0$. Consider
\begin{equation}\label{eq:heat}
 y_t+\A y=\one_{\D}u,\qquad y(0)=y_0\in L^2(\Om).
\end{equation}
We extend $u\in L^\infty(\D)$ by zero and set $\D_s=\{x\in\Om:(x,s)\in\D\}$ for almost every $s\in(0,T)$. Since $H=\A+\sigma I\geq I$, we have $\norm{e^{-t\A}}_{L^2\to L^2}\leq e^{\sigma t}$. The unique mild solution $y\in C([0,T];L^2(\Om))$ is given by
\[
 y(t)=e^{-t\A}y_0+\int_0^t e^{-(t-s)\A}\one_{\D_s}u(\cdot,s)\dd s,
 \qquad 0\leq t\leq T.
\]

We call $\mathcal K\geq0$ an admissible control bound if, for every $y_0\in L^2(\Om)$, there exists $u\in L^\infty(\D)$ such that
\[
 y(T)=0,\qquad \norm u_{L^\infty(\D)}\leq \mathcal K\norm{y_0}_2 .
\]
The control cost $\mathcal C(T,\D)$ is the infimum of these bounds, with $\inf\varnothing=+\infty$. It is finite if and only if \eqref{eq:heat} is null controllable by $L^\infty$ controls. Indeed, the kernel of the bounded terminal map $(y_0,u)\mapsto y(T)$ is a closed subspace of $L^2(\Om)\times L^\infty(\D)$. Under null controllability its projection onto $L^2(\Om)$ is surjective, so the open mapping theorem gives a uniform control bound.

\begin{theorem}\label{thm:heat}
Let $0<\alpha<1$ and $0<m\leq|\Om|$. There exists $C>0$ such that for all $T>0$ and all measurable $\D\subset\Om\times(0,T)$ with $|\D|\geq mT$,
\begin{equation}\label{eq:obs}
 \norm{e^{-T\A}g}_2\leq
 C\exp\!\left(C\big(T+T^{-1/(1-\alpha)}\big)\right)
 \int_{\D}|(e^{-t\A}g)(x)|\dd x\dd t,\qquad g\in L^2(\Om).
\end{equation}
The same factor $C\exp(C(T+T^{-1/(1-\alpha)}))$ bounds $\mathcal C(T,\D)$ from above. The constant $C$ depends only on the data in Theorem~\ref{thm:SI}.

For $0<\alpha<1$, assume also that the hypotheses of Theorem~\ref{thm:sharp} hold. For each $a\in(0,1)$ there are constants $c,C,T_0>0$, which may also depend on $a$ and $a_0$, such that
\begin{equation}\label{eq:cost}
 c T^{-1/(1-\alpha)}
 \leq\log\mathcal C\big(T,E_a\times(0,T)\big)
 \leq C T^{-1/(1-\alpha)},\qquad 0<T<T_0 .
\end{equation}
\end{theorem}

For a given set $\D$ of positive measure, take $m=|\D|/T$. The constant in \eqref{eq:obs} then depends on $\D$ only through this ratio.

\subsection{Observability on measurable sets}\label{sec:proof:obs}

We use measurable sections and a telescoping series as in \cite[Lemma~1 and the proof of Theorem~1]{AEWZ}. To obtain a uniform bound, we partition the observation times according to their measure.

\begin{proof}[Proof of the upper bound in Theorem~\ref{thm:heat}]
Put
\[
 \theta=\frac1{2-\alpha}\in(0,1),\qquad
 p=\frac{\theta}{1-\theta}=\frac1{1-\alpha}.
\]
We first work with the positive operator $H$ in \eqref{eq:shift}. Write $v(t)=e^{-tH}g$ and $N(t)=\norm{v(t)}_2$. Then $N$ is nonincreasing.

\step{Step 1. Selection of the times of observation}
Set $G=\{t\in(0,T):|\D_t|\geq m/2\}$.
By Fubini's theorem, $mT\leq|\D|\leq|\Om|\,|G|+mT/2$. It follows that
$|G|\geq mT/(2|\Om|)$. Take a measurable subset $G_0$ of $G$ of measure
$q=\min(1,|G|)$. Set $t_0=T$ and choose a decreasing sequence $t_j$ with
\[
 |G_0\cap(0,t_j)|=q2^{-j},\qquad j\geq1 .
\]
Such a choice is possible by continuity of $t\mapsto |G_0\cap(0,t)|$. For $j\geq0$, put $I_j=(t_{j+1},t_j)$ and $\Delta_j=q2^{-j-1}$. Then $|G_0\cap I_j|=\Delta_j$, and the set
\[
 G_j'=G_0\cap(t_{j+1}+\Delta_j/2,t_j)
\]
has measure at least $\Delta_j/2$.

\step{Step 2. A one-step estimate}
For $\lambda\geq1$, write $Q_\lambda=\one_{[1,\lambda]}(H)$. Its range is contained in $\Ran P_\lambda$. For almost every $t\in G_j'$ we have $|\D_t|\geq m/2$. Thus Theorem~\ref{thm:SI}, applied with $m/2$ in place of $m$, gives
\[
 \begin{aligned}
 N(t_j)&\leq N(t)\\
 &\leq C e^{C\lambda^\theta}\norm{Q_\lambda v(t)}_{L^1(\D_t)}
              +\norm{(I-Q_\lambda)v(t)}_2\\
 &\leq C e^{C\lambda^\theta}
       \left(\int_{\D_t}|v(x,t)|\dd x+
                       e^{-\lambda\Delta_j/2}N(t_{j+1})\right).
 \end{aligned}
\]
In the last line we used $\norm{w}_{L^1(\D_t)}\leq|\Om|^{1/2}\norm w_2$ and the spectral bound $\norm{(I-Q_\lambda)v(t)}_2\leq e^{-\lambda(t-t_{j+1})}N(t_{j+1})$. Averaging over $G_j'$ gives
\begin{equation}\label{eq:one}
 N(t_j)\leq \frac{C}{\Delta_j} e^{C\lambda^\theta} O_j
       +C e^{C\lambda^\theta-\lambda\Delta_j/2}N(t_{j+1}),\qquad
 O_j=\int_{I_j}\int_{\D_t}|v(x,t)|\dd x\dd t .
\end{equation}

\step{Step 3. Summation}
Let $\lambda=(B_0/\Delta_j)^{1/(1-\theta)}$ with $B_0\geq1$ and put $Z_j=\Delta_j^{-p}$. Then
\[
 \lambda^\theta=B_0^p Z_j,\qquad \lambda\Delta_j=B_0^{p+1}Z_j,
 \qquad Z_{j+1}=2^p Z_j .
\]
For a constant $C_1$ independent of $B_0$ and $j$, the coefficient of $O_j$ in \eqref{eq:one} is at most $e^{D Z_j}$ with $D=C_1(1+B_0^p)$. Indeed, $\Delta_j\leq1$ and $\log(C/\Delta_j)\leq C' Z_j$. Increasing $C_1$ if needed, we may bound the second coefficient by $e^{(D-B_0^{p+1}/2)Z_j}$. Choose $B_0$ so large that $B_0^{p+1}/2\geq 2^pD$. Multiplication of \eqref{eq:one} by $e^{-D Z_j}$ now gives
\[
 e^{-D Z_j}N(t_j)-e^{-D Z_{j+1}}N(t_{j+1})\leq O_j .
\]
Since $N(t_j)\leq\norm g_2$ and $Z_j\to\infty$, summing over $j\geq0$ yields
\[
 \norm{e^{-TH}g}_2\leq e^{D(2/q)^p}\int_{\D}|(e^{-tH}g)(x)|\dd x\dd t .
\]
The bound $q\geq\min(1,mT/(2|\Om|))$ gives $D(2/q)^p\leq C(1+T^{-p})$. Using $e^{-tH}=e^{-\sigma t}e^{-t\A}$ gives \eqref{eq:obs}.

\step{Step 4. Duality}
The following duality argument applies for all $0<\alpha<2$. A number $\mathcal K\geq0$ is an admissible control bound if and only if
\begin{equation}\label{eq:reverse}
 \norm{e^{-T\A}g}_2\leq \mathcal K
           \int_\D |(e^{-(T-t)\A}g)(x)|\dd x\dd t
 \qquad\text{for all }g\in L^2(\Om).
\end{equation}
Necessity follows by testing the identity $y(T)=0$ against $g$ and taking the supremum over unit initial data. Conversely, suppose \eqref{eq:reverse} holds. For fixed $y_0$, define the linear functional
\[
 (e^{-(T-t)\A}g)|_{\D}\longmapsto -(g,e^{-T\A}y_0)_{L^2(\Om)}
\]
on the subspace of $L^1(\D)$ formed by these restrictions. We take the inner product to be linear in the first variable. By self-adjointness and \eqref{eq:reverse}, the functional is well defined and has norm at most $\mathcal K\norm{y_0}_2$. The Hahn--Banach theorem and $L^1$--$L^\infty$ duality give an extension
$z\mapsto\int_\D z\overline u\dd x\dd t$ with
$\norm u_{L^\infty(\D)}\leq \mathcal K\norm{y_0}_2$.
The defining identity then gives $(g,y(T))_{L^2(\Om)}=0$ for every $g$, as required.

For $0<\alpha<1$, apply \eqref{eq:obs} to
$\{(x,t):(x,T-t)\in\D\}$, which has measure $|\D|$.
This gives \eqref{eq:reverse} with $\mathcal K=C\exp(C(T+T^{-p}))$.
\end{proof}

\subsection{The lower bound for the control cost}\label{sec:proof:cost}
We first derive a necessary estimate valid for all $0<\alpha<2$, all $T>0$ and all admissible control bounds $\mathcal K$ under the hypotheses of Theorem~\ref{thm:sharp}. Fix $a\in(0,1)$ and $0<l<\min\{a,a_0\}$. Let $g_n$ be the normalized quasimodes of Lemma~\ref{lem:residual} for this $l$. These functions are supported in $\{r\leq l/2\}$. By Lemma~\ref{lem:modes} and the nonnegativity of $\A_0$, there is a constant $C_0>0$, independent of $n$, such that $0\leq\mu_n\leq C_0 n^{2-\alpha}$. Duhamel's formula gives
\[
 e^{-t\A}g_n-e^{-t\mu_n}g_n
 =-\int_0^t e^{-(t-s)\A}e^{-s\mu_n}(\A-\mu_n)g_n\dd s .
\]
Thus \eqref{eq:residual} and the semigroup bound yield
\begin{equation}\label{eq:duhamel}
 \norm{e^{-t\A}g_n-e^{-t\mu_n}g_n}_2
 \leq Ct e^{\sigma T-cn},\qquad 0\leq t\leq T .
\end{equation}
Since $g_n$ vanishes almost everywhere on $E_a$, applying \eqref{eq:duhamel} at time $T-t$ and using the Cauchy--Schwarz inequality in the spatial variables and the triangle inequality give
\[
 \begin{aligned}
 \int_0^T\int_{E_a}|e^{-(T-t)\A}g_n|\dd x\dd t
 &\leq C T^2 e^{\sigma T-cn},\\
 \norm{e^{-T\A}g_n}_2
 &\geq e^{-C_0 T n^{2-\alpha}}-C T e^{\sigma T-cn}.
 \end{aligned}
\]
Consequently, by \eqref{eq:reverse}, any admissible control bound $\mathcal K$ for $E_a\times(0,T)$ satisfies
\begin{equation}\label{eq:heatlower}
 e^{cn-C_0Tn^{2-\alpha}}\leq Ce^{\sigma T}(T+\mathcal K T^2)
\end{equation}
for all sufficiently large $n$, with $c,C,C_0$ independent of $n$ and $T$.

\begin{proof}[Proof of \eqref{eq:cost}]
Let $0<\alpha<1$. The upper bound follows from the first part of Theorem~\ref{thm:heat} with $m=|E_a|$. For the lower bound, choose $b_*>0$ such that $C_0b_*^{1-\alpha}\leq c/2$ and set
\[
 n=\left\lfloor b_*T^{-1/(1-\alpha)}\right\rfloor .
\]
For all sufficiently small $T>0$, the integer $n$ is large enough for \eqref{eq:heatlower} to apply and satisfies $n\geq b_*T^{-1/(1-\alpha)}/2$. Since $n\leq b_*T^{-1/(1-\alpha)}$, we have $T n^{1-\alpha}\leq b_*^{1-\alpha}$ and hence $C_0Tn^{2-\alpha}\leq cn/2$. Taking the infimum over all admissible control bounds $\mathcal K$ in \eqref{eq:heatlower}, we obtain
\[
 \mathcal C(T,E_a\times(0,T))
 \geq C^{-1}T^{-2}\exp\!\left(\frac{cb_*}{4}T^{-1/(1-\alpha)}-\sigma T\right)-T^{-1}.
\]
Taking logarithms for sufficiently small $T$ proves the lower bound.
\end{proof}

\subsection{Obstructions to null controllability}\label{sec:supercritical}

\begin{proposition}\label{prop:obstruction}
Let $1\leq\alpha<2$ and let the hypotheses of Theorem~\ref{thm:sharp} hold. Fix $a\in(0,1)$. If $\alpha>1$, then $\mathcal C(T,E_a\times(0,T))=+\infty$ for every $T>0$. If $\alpha=1$, there is $T_1>0$ such that $\mathcal C(T,E_a\times(0,T))=+\infty$ for every $0<T<T_1$.
\end{proposition}

\begin{proof}
Fix $T>0$ and suppose that there exists a finite admissible control bound $\mathcal K$.
By \eqref{eq:heatlower}, for all sufficiently large $n$,
\[
 cn-C_0Tn^{2-\alpha}
 \leq \log\!\big(Ce^{\sigma T}(T+\mathcal K T^2)\big).
\]
If $\alpha>1$, then $n^{1-\alpha}\to0$ and hence
\[
 cn-C_0Tn^{2-\alpha}
 =n\left(c-C_0Tn^{1-\alpha}\right)\longrightarrow+\infty,
\]
which contradicts the bounded right-hand side.
If $\alpha=1$, the same expression equals $n(c-C_0T)$ and tends to $+\infty$ whenever $0<T<c/C_0$. Taking for instance $T_1=c/(2C_0)$ proves the second assertion.
Thus no finite admissible control bound exists. By the definition of the control cost, this gives the stated equality.
\end{proof}

\begin{remark}\label{rem:obstruction}
The obstruction persists on every positive-measure subset of $E_a\times(0,T)$ by extension of the control by zero.

For the scalar square model with $M=I$, $V=0$ and $\alpha=1$, consider the strip $a<x_1<b$ with $0<a<b<1$. After interchanging the coordinates, we obtain from \cite[Theorem~4.6]{YGSZ} that the system is null controllable with $L^2$ controls if and only if $T>a$. This result does not establish sufficiency for $L^\infty$ controls. Proposition~\ref{prop:obstruction} gives no exact threshold for the perturbed models.
\end{remark}

\section{Extension to higher dimensions}\label{sec:higher}

Let $\mathcal N\ge2$ and let $\Om\subset\R^{\mathcal N}$ be a bounded connected domain with $C^2$ boundary. Set $r(x)=\dist(x,\partial\Om)$. We assume that $M$ is real, symmetric and Lipschitz on $\overline\Om$, with
\[
 \nu|\xi|^2\le M(x)\xi\cdot\xi\le\nu^{-1}|\xi|^2
 \qquad\text{for all }x\in\overline\Om,\ \xi\in\R^{\mathcal N}.
\]
Let $V\in L^\infty(\Om;\R)$. We define $\A$, $\mathcal V_\alpha$, $H$ and $P_\Lambda$ as in Sections~\ref{sec:setting} and \ref{sec:prelim}, with $\R^{\mathcal N}$ in place of $\R^2$.

\subsection{The upper bound}\label{sec:higher:SI}

\begin{theorem}\label{thm:SI-N}
Let $0<\alpha<2$ and $0<m\le|\Om|$. There exists $C>0$ such that for every measurable set $E\subset\Om$ with $|E|\ge m$,
\begin{equation}\label{eq:SI-N}
 \norm{P_\Lambda f}_2
 \le C\exp\!\left(C\Lambda^{1/(2-\alpha)}\right)
       \norm{P_\Lambda f}_{L^2(E)}
 \qquad\text{for all }\Lambda\ge0,\ f\in L^2(\Om).
\end{equation}
The constant depends only on $\mathcal N,\Om,\alpha,\nu,\norm M_{C^{0,1}(\overline\Om)},\norm V_\infty$ and $m$. The same conclusion holds with $L^1(E)$ in place of $L^2(E)$.
\end{theorem}

\begin{proof}
If $\Ran P_\Lambda=\{0\}$, the assertion is immediate. Assume that $\Ran P_\Lambda\neq\{0\}$. We describe the changes needed in the proof of Theorem~\ref{thm:SI}. In a collar of $\partial\Om$ the normal coordinates $x=y+r\boldsymbol n(y)$ satisfy
\[
 \dd x=\mathcal J(y,r)\dd y\dd r,\qquad 0<c\le \mathcal J(y,r)\le C .
\]
Here $\dd y$ denotes surface measure on $\partial\Om$.
Integrating \eqref{eq:line} along the normals and over $\partial\Om$ gives the same two boundary estimates as in Lemma~\ref{lem:mass}. The first estimate and Rellich compactness on $\{r>l\}$ for fixed small $l$ give the compact embedding $\mathcal V_\alpha\hookrightarrow L^2(\Om)$. The second gives \eqref{eq:mass2} with $2\kappa=2-\alpha$, hence \eqref{eq:mass}. The extension estimates \eqref{eq:extenergy} follow from the spectral theorem. Appendix~\ref{sec:app:interior} proves \eqref{eq:interior} in dimension $\mathcal N$.

For the Carleman estimate, take $B=\diag(M,r^{-\alpha})$ and $\nabla=(\nabla_x,\pa_s)$ in \eqref{eq:L}. The weight in Lemma~\ref{lem:weight} depends only on $r$ and $s$. The integrations by parts in Proposition~\ref{prop:carl} give \eqref{eq:identity} with all indices in \eqref{eq:R} running from $1$ to $\mathcal N+1$. Write $Y'$ for the spatial part of $Y$ and set $Y_n=Y'\cdot\nabla_x r$, with the same convention for $X_n$. Put $\eta_2=r^{-\alpha/2}v_s$ and $\eta_1=r^{-\alpha/2}\phi_s$. Then
\[
 D^2\phi(Y,Y)=\phi_{rr}Y_n^2+2\phi_{rs}Y_nY_{\mathcal N+1}
             +\phi_{ss}Y_{\mathcal N+1}^2+\phi_rD_x^2r(Y',Y').
\]
Since $D_x^2r$ is bounded in the collar, $Y_{\mathcal N+1}=r^{-\alpha/2}\eta_2$ and $|Y'|^2+\eta_2^2\le Ce_0$, this gives \eqref{eq:hessian}. In both terms of \eqref{eq:R}, separate the derivative of the last diagonal entry of $B$. This gives
\[
 \mathcal R=\frac{2\alpha}{r}X_n\eta_2^2-\frac{4\alpha}{r}Y_n\eta_1\eta_2+\mathcal R_0,
 \qquad |\mathcal R_0|\le Ce_0 .
\]
Indeed, $\partial_sM=0$, so only spatial components of $X$ and $Y$ multiply derivatives of $M$. The Hessian estimate with $X$ in place of $Y$ and the identity $(X\cdot\nabla)r^{-\alpha}=-\alpha r^{-\alpha-1}X_n$ give the lower bound for $X\cdot\nabla q$ in Step~4 of Proposition~\ref{prop:carl}. Thus \eqref{eq:positivegradient} and \eqref{eq:positivezero} hold, and the absorption argument gives \eqref{eq:carl} with constants independent of $d$.

Choose $0<\delta<\delta_0$, $L>1$ and $A_0>0$ so that the preceding higher-dimensional argument gives \eqref{eq:carl}. Use the parameters $a=\delta/2$ and $S=2L$ in Lemma~\ref{lem:interior}. Choose $R_0=16$, and then choose $c_*>0$ such that $R_0c_*<\delta/4$ and $R_0c_*\leq c_0$, where $c_0$ and $c_1$ are the constants supplied by the dimension-dependent form of \eqref{eq:mass} established above. Choose $A_*\geq\max\{A_0,1\}$ large enough for the absorption conditions in Steps~1 and~3 of the proof of Theorem~\ref{thm:SI}, independently of $h$, $f$ and $E$. Now let $E\subset\Om$ be measurable with $|E|\ge m$, and let $f\in\Ran P_\Lambda$ be a real unit vector. Set $h=(\Lambda+\sigma)^{1/2}$ and $\eps=\norm f_{L^2(E)}$. Put $d=c_*h^{-1/\kappa}$ and $\tau=A_*/d$ as in \eqref{eq:dscale}. Apply \eqref{eq:carl} to $\chi U$ from \eqref{eq:chi}. The fixed outer region is controlled by \eqref{eq:interior}. On the dyadic layers, \eqref{eq:extenergy} and $hd^\kappa=c_*^\kappa$ give \eqref{eq:dyadic} with the same factor $d^{\kappa-2}$. The bounds \eqref{eq:inner} and \eqref{eq:ends} follow as before. In the lower bound, \eqref{eq:mass} applies to $U_s$ and the factor $r^{-\alpha}$ in \eqref{eq:grad} cancels the density of $\mu$. The lower bound in Step~3 of Section~\ref{sec:proof:SI} therefore gives
\[
 \eps\ge c\exp(-Ch^{1/\kappa}).
\]
Homogeneity and decomposition into real and imaginary parts give \eqref{eq:SI-N}. The reduction to a subset of $E$ of measure at least $m/2$ gives the $L^1(E)$ estimate as in the planar case.
\end{proof}

\subsection{Sharpness on the unit ball}\label{sec:higher:ball}

\begin{theorem}\label{thm:sharp-N}
Let $\mathcal N\ge3$, $\Om=B_1(0)\subset\R^{\mathcal N}$, $M=I$, $V=0$ and $0<\alpha<2$. For each $a\in(0,1)$ there exist $c>0$ and $\Lambda_0>0$ such that for every $\Lambda\ge\Lambda_0$ there is a unit vector $f\in\Ran P_\Lambda$ satisfying
\begin{equation}\label{eq:lowerSI-N}
 \norm f_{L^2(E)}\le\exp\!\left(-c\Lambda^{1/(2-\alpha)}\right)\norm f_2
\end{equation}
for every measurable $E\subset\{x\in\Om:r(x)\ge a\}$.
\end{theorem}

\begin{proof}
Write $x=(\varrho\cos\vartheta,\varrho\sin\vartheta,z)$, where $z\in\R^{\mathcal N-2}$, and recall that $r=1-|x|$. For an integer $n\ge1$, let $\mathcal T$ rotate the argument through $\pi/n$ in the first two coordinates. As in the disk case of Lemma~\ref{lem:modes}, the alternating projection $\Pi_n$ has range $F_n=\{u\in L^2(\Om):\mathcal T u=-u\}$ and commutes with the resolvent of $\A$ by rotational invariance of the form. At fixed $\varrho>0$ and $z$, the angular slices of a function in $\Pi_n C_c^\infty(\Om)$ have period $2\pi/n$ and mean zero on each period. Since $r$ is constant on each circle and $|\pa_\vartheta u|\le\varrho|\nabla u|\le|\nabla u|$, the periodic Poincar\'e inequality gives
\begin{equation}\label{eq:tangent-N}
 \form(u,u)\ge n^2\int_\Om r^\alpha |u|^2\dd x,
 \qquad u\in F_n\cap\mathcal V_\alpha .
\end{equation}
The passage to the form domain follows by density, since $\Pi_n$ is a finite sum of rotations with constant coefficients.

Choose a nonzero $\chi\in C_c^\infty((1/4,1/2))$ and a smooth function $\Theta$ on $[0,1]$ which vanishes on $[0,1/2]$ and equals one on $[3/4,1]$. Set
\[
 w_n(x)=\chi(nr)\Theta(\varrho/|x|)\sin(n\vartheta),
\]
and set $w_n=0$ on the axis $\varrho=0$. On its support $|x|\ge1/2$ and $\varrho\ge1/4$. Thus $w_n\in F_n\cap C_c^\infty(\Om)$ and $|\nabla w_n|\le Cn$. The support has volume at most $C/n$ and $r^\alpha\le Cn^{-\alpha}$ there. The band $\{x\in\partial B_1(0):\varrho\ge3/4\}$ has positive surface measure and is invariant under rotations in $\vartheta$. The average of $\sin^2(n\vartheta)$ on this band is $1/2$. Integration in polar coordinates gives
\[
 \norm{w_n}_2^2\ge c\int_0^1|\chi(nr)|^2(1-r)^{\mathcal N-1}\dd r\ge c'/n,
 \qquad
 \frac{\form(w_n,w_n)}{\norm{w_n}_2^2}\le C_0 n^{2-\alpha}.
\]

By compactness and the commutation of $\Pi_n$ with the resolvent, the minimum of the Rayleigh quotient on $F_n\cap\mathcal V_\alpha$ is attained by a unit eigenfunction $u_n$ with eigenvalue $\mu_n\le C_0n^{2-\alpha}$.
Set $p(x)=(n/2)\max\{r(x)-a/2,0\}$.
Since $p$ is radial and Lipschitz, $e^p u_n$ belongs to $F_n\cap\mathcal V_\alpha$.
Testing with $e^{2p}u_n$ as in Step~3 of Lemma~\ref{lem:modes}, using \eqref{eq:tangent-N} and $|\nabla p|\le n/2$, gives
\[
 \int_\Om\left(\frac34 n^2r^\alpha-\mu_n\right)e^{2p}|u_n|^2\dd x\le0 .
\]
For large $n$, the coefficient in parentheses is at least $d_an^2$ on $\{r\ge a/2\}$ for some $d_a>0$, since $\mu_n/n^2\le C_0n^{-\alpha}$.
On the complement $p=0$ and the coefficient is at least $-\mu_n$. Thus
\[
 d_a n^2 e^{na/2}\int_{\{r\ge a\}}|u_n|^2\dd x\le\mu_n .
\]
Take $n=\lfloor(\Lambda/(2C_0))^{1/(2-\alpha)}\rfloor$. For large $\Lambda$ we have $\mu_n\le\Lambda$ and $n\ge c\Lambda^{1/(2-\alpha)}$. Taking square roots and decreasing the constant in the exponent gives \eqref{eq:lowerSI-N} with $f=u_n$.
\end{proof}

\begin{remark}
    Since $|\{r\ge a\}|\to|\Om|$ as $a\downarrow0$, the power in Theorem~\ref{thm:SI-N} cannot be reduced even on the unit ball if $0<m<|\Om|$ is fixed. Indeed, choose $a\in(0,1)$ with $|\{r\ge a\}|\ge m$. If \eqref{eq:SI-N} remained valid after replacing $1/(2-\alpha)$ by a smaller exponent and with a constant independent of the measurable set, then applying it to $E=\{r\ge a\}$ and to the unit vector from Theorem~\ref{thm:sharp-N} would yield
\[
 1\le C\exp\!\left(C\Lambda^\theta-c\Lambda^{1/(2-\alpha)}\right)
\]
for all large $\Lambda$, where $\theta$ denotes the smaller exponent. This is impossible as $\Lambda\to\infty$.
\end{remark}

\section{Appendix}\label{sec:app}

\subsection{The trace at the degenerate boundary}\label{sec:app:bc}
For $\alpha\geq1$ we show that every $g\in C^\infty(\overline\Om)$ supported away from the nondegenerate sides belongs to $\mathcal V_\alpha$.
Choose $0<l_j<\delta_0$ with $l_j\downarrow0$, put $\eps_j=l_j^2$ and set
\[
 I_j=\int_{\eps_j}^{l_j}z^{-\alpha}\dd z .
\]
Then $I_j\to\infty$, with $I_j=\log(1/l_j)$ when $\alpha=1$.
Define $\zeta_j$ to be zero for $r\leq\eps_j$, one for $r\geq l_j$ and
\[
 \zeta_j(r)=I_j^{-1}\int_{\eps_j}^r z^{-\alpha}\dd z\qquad(\eps_j<r<l_j).
\]
Along each normal, $\int_{\eps_j}^{l_j}r^\alpha|\zeta_j'|^2\dd r=I_j^{-1}\longrightarrow0$.
The product rule and the Jacobian bounds show that $\zeta_jg\to g$ in the norm defining $\mathcal V_\alpha$.
Each product belongs to $H^1(\Om)$ and has compact support in $\Om$.
Mollification therefore produces a sequence in $C_c^\infty(\Om)$ converging to $\zeta_jg$ in that norm, since $r^\alpha$ is bounded above.
Hence $g\in\mathcal V_\alpha$.

For every $u\in\mathcal V_\alpha$, the trace of $u$ on the three nondegenerate sides of the square vanishes locally away from $x_1=0$. Indeed, on any compact portion of those sides the weight $r^\alpha$ is bounded below, so the norm defining $\mathcal V_\alpha$ controls the local $H^1$ norm. The zero traces of test functions therefore pass to $u$, in accordance with the Sobolev trace theorem \cite[Theorem~1, Section~5.5]{Evans}.

\subsection{Proof of Lemma~\ref{lem:interior}}\label{sec:app:interior}
\begin{proof}
We give the proof in spatial dimension $\mathcal N\geq2$ for case (i), including the setting of Theorem~\ref{thm:SI-N}, and in dimension two for case (ii).
Set $A=r^\alpha M$ and fix a compact set $K_*\subset\Om$ with $|\Om\setminus K_*|<m/4$.

In case (ii) extend $U$ oddly across the three nondegenerate sides.
For a reflection with linear part $J$, extend $A$ by $JAJ^\top$ at the reflected point and extend $W$ evenly.
The diagonal entries of $A$ extend evenly and the mixed entry oddly.
The boundary assumption on $m_{12}$ preserves Lipschitz continuity away from $x_1=0$.
The zero trace of $U$ gives an $H^1_{\rm loc}$ extension there.
To verify the weak equation, change variables in the reflected half and use the difference of the two test functions on the original half.
This difference has zero trace on the reflecting side.
Successive reflections give the same conclusion at the corners on $x_1=1$ and allow a $2$-periodic extension in $x_2$.
On any fixed finite union of reflected copies, the bounds in \eqref{eq:extenergy} change by at most a fixed factor.

In both cases choose connected smooth open sets with
\[
 K_*\cup K_a\subset O_0\Subset O_1\Subset O_2
\]
such that $\overline O_2$ lies in a region where $A$ is uniformly elliptic and Lipschitz.
This is possible by joining a finite cover of the compact set by interior balls with paths in the domain, using the reflected domain in case (ii).
Fix these sets independently of $E,h$ and $f$.

Following \cite[Lemmas~3.1 and 3.2]{LBM}, let $p$ be the unique weak solution of
\[
 -\diver_x(A\nabla_x p)+Wp=0\quad\text{in }O_2,\qquad
 p=1\quad\text{on }\partial O_2 .
\]
Since $W\geq1$, the weak maximum principle gives $p\leq1$. For large $b_0>0$ the function $w(x)=\exp(b_0(x_1-\sup_{O_2}x_1))$ is a subsolution. Indeed,
\[
 w^{-1}\big(-\diver_x(A\nabla_x w)+Ww\big)
 =-b_0^2 A_{11}-b_0\diver_x(Ae_1)+W\leq0 .
\]
Since $w\leq1$ on the boundary, comparison gives $0<c\leq w\leq p\leq1$.
To obtain a Lipschitz bound, fix $q>\mathcal N$ and consider the nondivergence form of the equation,
\[
 \sum_{i,j=1}^{\mathcal N} A_{ij}\pa_{ij}p
 +\sum_{i,j=1}^{\mathcal N}(\pa_i A_{ij})\pa_jp-Wp=0.
\]
The leading coefficients are uniformly elliptic and Lipschitz on $\overline O_2$.
The lower order coefficients are bounded and $-W\leq0$.
Since $O_2$ is smooth and the boundary data are constant, the Dirichlet problem has a strong $W^{2,q}(O_2)$ solution by \cite[Theorem~9.15]{GT}.
It satisfies the divergence form equation weakly, hence agrees with $p$ by uniqueness.
The interior estimate \cite[Theorem~9.11]{GT} and the Sobolev--Morrey embedding \cite[Theorem~7.26]{GT} give, for $\gamma=1-\mathcal N/q$,
\[
 \norm p_{C^{1,\gamma}(\overline O_1)}
 \leq C\norm p_{W^{2,q}(O_1)}\leq C\norm p_{L^q(O_2)}\leq C .
\]

Set $v=U/p$. For a smooth test function $\psi$ with compact support in $O_1\times\R$, test the equation for $U$ with $p\psi$ and the equation for $p$ with $U\psi$, integrating the latter in $s$.
Subtraction and symmetry of $A$ give
\[
 \diver_{x,s}\!\left(p^2\diag(A,1)\nabla_{x,s}v\right)=0 .
\]
The coefficient matrix is uniformly elliptic and Lipschitz on $O_1\times\R$.
The local boundedness estimate and the local $C^{1,\gamma}$ regularity estimate for divergence form equations with H\"older coefficients \cite[Theorem~8.24 and Corollary~8.36]{GT}, applied to the real and imaginary parts in $O_1\times(-S-2,S+2)$, together with \eqref{eq:extenergy}, give
\[
 \sup_{O_0\times(-S-1,S+1)}|\nabla_{x,s}v|\leq Ce^{Ch}.
\]
Here we use the local $L^2$ bound for $v$ furnished by $p\geq c$.
By \eqref{eq:extension}, $p\,\pa_s v(\cdot,0)$ agrees with $f$ in $L^2$ on $O_0\cap\Om$.
We use this continuous representative on $K_*$ and first assume that $f$ is real.

With $\eps=\norm f_{L^2(E)}$, put
\[
 E_0=E\cap K_*\cap\{|f|\leq 2\eps/\sqrt m\}.
\]
Chebyshev's inequality gives $|E_0|\geq m/2$ if $\eps>0$, and the same bound follows from $f=0$ almost everywhere on $E$ if $\eps=0$.
Since $v(\cdot,0)=0$, we have
\[
 \sup_{E_0\times\{0\}}|\nabla_{x,s}v|
 =\sup_{E_0}|f/p|\leq C\eps .
\]

Let $\omega_{\mathcal N}$ be the volume of the unit ball in $\R^{\mathcal N}$.
Projecting a covering of $E_0\times\{0\}$ by balls of radii $\ell_i$ onto the spatial variables gives
$|E_0|\leq\omega_{\mathcal N}\sum_i\ell_i^{\mathcal N}$.
Thus the $\mathcal N$-dimensional Hausdorff content is at least $m/(2\omega_{\mathcal N})$.
Apply \cite[Theorem~5.1]{LM} on $O_0\times(-S-1,S+1)$ in dimension $\mathcal N+1$.
In the notation of that theorem, choose the Hausdorff-content increment equal to the small dimension-dependent constant occurring in its statement, so that the content order is $\mathcal N$, and use the threshold $m/(4\omega_{\mathcal N})$.
Both $E_0\times\{0\}$ and $K_a\times[-S,S]$ have a fixed positive distance from the boundary of this cylinder.
For some $\beta\in(0,1)$ independent of $E,h,f$ we obtain
\[
 \sup_{K_a\times[-S,S]}|\nabla_{x,s}v|
 \leq C(C\eps)^\beta(Ce^{Ch})^{1-\beta}\leq Ce^{Ch}\eps^\beta.
\]
Integrating in $s$ gives the same estimate for $v$.
Since $U=pv$ and $p$ has a uniform Lipschitz bound, \eqref{eq:interior} follows.
For complex $f$, apply the argument to the real and imaginary parts, using the same $E_0$ and the upper bound $2\eps/\sqrt m$ for each part there.
\end{proof}

\subsection{Proof of Lemma~\ref{lem:weight}}\label{sec:app:weight}
\begin{proof}
Formula \eqref{eq:F} follows from \eqref{eq:rhobounds}. In particular, $r\leq F(r)\leq5r/4$. Put $u=s/r^\kappa$ and $\langle u\rangle=(1+u^2)^{1/2}$. For $l=1,2$ we have
\[
 G_l=rR_l^{-q_l}\langle u\rangle^{q_l}.
\]
If $|s|\leq d^\kappa$, then $|u|\leq1$, and $8\sum_l L^{-q_l}G_l\leq r/2$ for large $L$. If $|s|\geq D(r)$, choose $l$ for which $R_l=\min\{R_1,R_2\}$. Then $|u|\geq LR_l$ and $L^{-q_l}G_l\geq r$. This proves \eqref{eq:levels}.

Consider $G=c_d(s^2+r^{2\kappa})^{q/2}$, where $(c_d,q)$ is either $(d^{bq_1},q_1)$ or $(1,q_2)$. Write $Z=s^2+r^{2\kappa}$. Then
\[
 G_s=c_d q sZ^{q/2-1},\qquad G_r=c_d q\kappa r^{2\kappa-1}Z^{q/2-1}.
\]
A further differentiation, using $s^2\leq Z$ and $r^{2\kappa}\leq Z$, yields
\[
 |G_{ss}|\leq C c_d Z^{q/2-1},\quad
 |G_{rs}|\leq C c_d r^{2\kappa-1}Z^{(q-3)/2},\quad
 |G_{rr}|\leq C c_d r^{2\kappa-2}Z^{q/2-1}.
\]
Using $s=r^\kappa u$ and the identity
$c_d r^{\kappa q}=rR_l^{-q_l}$ for the corresponding $l$,
the preceding formulas give, for $1\leq i+j\leq2$,
\[
 r^{i+\kappa j-1}|\pa_r^i\pa_s^jG_l|
 \leq C R_l^{-q_l}\langle u\rangle^{q_l-1}.
\]
Since $\langle u\rangle\leq3LR_l$ on $\Q_d$ and $q_l>1$, multiplication by $L^{-q_l}$ bounds the last expression by $C/(LR_l)$. Summing in $l$ proves \eqref{eq:derivatives}.
\end{proof}

\end{document}